\documentclass[12pt,reqno]{amsart}
\usepackage{geometry,titletoc,stix2}
\usepackage{amsmath,mathtools,enumitem,xcolor,indentfirst,setspace,fancyhdr}
\usepackage[colorlinks,linkcolor=red,citecolor=blue,urlcolor=black,linktocpage]{hyperref}
\theoremstyle{plain}
\newtheorem{thm}{Theorem}[section]
\newtheorem{lem}[thm]{Lemma}
\newtheorem{prop}[thm]{Proposition}
\newcommand{\thmref}[1]{Theorem~\ref{#1}}
\newcommand{\lemref}[1]{Lemma~\ref{#1}}
\newcommand{\propref}[1]{Proposition~\ref{#1}}
\DeclareMathOperator{\Ric}{Ric}
\DeclareMathOperator{\diver}{div}
\DeclareMathOperator{\tr}{tr}
\newcommand{\R}{{\mathbb R}}
\newcommand{\bbS}{{\mathbb S}}
\renewcommand{\bar}{\overline}

\renewcommand{\phi}{\varphi}
\newcommand{\cC}{{\mathcal C}}
\newcommand{\cH}{{\mathcal H}}
\newcommand{\cK}{{\mathcal K}}

\setlist[itemize]{leftmargin=*}
\setlist[enumerate]{leftmargin=*}

\numberwithin{equation}{section} 

\allowdisplaybreaks[2]

\DeclareMathSymbol{w}{\mathalpha}{operators}{`w}
\newcommand{\Sph}{\bbS^2}
\newcommand{\A}{\mathring A}
\newcommand{\Id}{\mathrm{Id}}
\newcommand{\dSph}{\,d\sigma}
\newcommand{\tf}{\mathrm{tf}}
\newcommand{\mk}{m_{\rm H}}
\newcommand{\adm}{m_{\rm ADM}}

\title[A Penrose-Type Inequality for the\Hawking Mass near Infinity]{A Penrose-Type Inequality for the Hawking Mass near Infinity}

\author{Guodong Wei}

\address{Guodong Wei, School of Mathematics (Zhuhai), Sun Yat-sen University,
Zhuhai, Guangdong, 519082, China}
\email{weigd3@mail.sysu.edu.cn}

\begin{document}
\raggedbottom

\begin{abstract}
Let $(M,g)$ be a smooth Riemannian three-manifold with an
asymptotically flat end of positive ADM mass $m$. Suppose that
$g=\delta+O_2(|x|^{-q})$ for some $q>1/2$ and that $R_g\geq0$
near infinity. We prove that the Hawking mass of every smooth embedded
two-sphere $\Sigma$ with sufficiently large inner radius in
this end satisfies
\[
    \mk(\Sigma)\leq m.
\]
We impose no restriction on the area of $\Sigma$ and do not
assume that $\Sigma$ is outer-minimizing or mean-convex.

The upper bound is sharp. Equality holds if and only if
$\Sigma$ encloses the core and its closed exterior is isometric
to a Schwarzschild exterior of mass $m$ bounded by a centered
coordinate sphere.
\end{abstract}

\maketitle

{\small
\begin{spacing}{1.08}
\dottedcontents{section}[1cm]{}{2em}{5pt}
\tableofcontents
\end{spacing}
}

\section{Introduction}\label{intro}
Let $\Sigma$ be a smooth embedded two-sphere in a smooth Riemannian
three-manifold $(M,g)$, and let $\nu$ be a unit normal vector field
along $\Sigma$. Denote by $\gamma$ and $d\mu_g$ the induced metric
and area element on $\Sigma$, respectively. We define the second
fundamental form and the mean curvature of $\Sigma$ by
\[
    A(U,V)=g(\nabla^g_U\nu,V)
    \quad\text{and}\quad
    H=\tr_\gamma A,
\]
respectively. With this convention, the unit sphere
$\mathbb{S}^{n-1}\subset\mathbb{R}^n$ has constant mean curvature
$n-1$ with respect to the outward unit normal. We write $H_\Sigma$
or $H_g$ when we wish to indicate the surface or the ambient metric,
respectively. The Willmore functional of $\Sigma$ is defined by
\[
    \mathcal{W}(\Sigma)=\int_{\Sigma}H^2\,d\mu_g.
\]

In the time-symmetric setting, the Hawking mass of $\Sigma$
\cite{HW} is given by
\[
    \mk(\Sigma)
    =\sqrt{\frac{|\Sigma|_g}{16\pi}}
    \left(1-\frac{\mathcal{W}(\Sigma)}{16\pi}\right),
\]
where $|\Sigma|_g$ denotes the area of $\Sigma$ with respect to $g$.

Motivated by the cosmic censorship conjecture, Penrose~\cite{Penrose}
proposed in 1973 a lower bound for the total mass of an isolated
system in terms of the area of a black hole horizon. In the
time-symmetric case, the outermost minimal surface plays the
role of the horizon.

Let $(M,g)$ be a complete asymptotically flat three-manifold
with nonnegative scalar curvature and let $\Sigma_0$ denote
its outermost minimal surface. The Riemannian Penrose inequality
asserts that
\[
    \sqrt{\frac{|\Sigma_0|_g}{16\pi}}\leq\adm,
\]
with equality if and only if the exterior of $\Sigma_0$ is
isometric to the Schwarzschild exterior bounded by its horizon.
When $\Sigma_0$ is connected, the left-hand side is precisely
$\mk(\Sigma_0)$.

 Geroch~\cite{Geroch}
observed that in such a manifold the Hawking mass is nondecreasing
along a smooth inverse mean curvature flow of two-spheres.
Jang and Wald~\cite{JW} pointed out that this would give the
Penrose inequality if one could flow $\Sigma_0$ out to infinity
with the Hawking mass tending to $\adm$. Huisken and Ilmanen~\cite{HI} proved the inequality for a connected
horizon by introducing a weak formulation of inverse mean curvature flow. Subsequently,
Bray~\cite{Bray} proved the inequality for possibly disconnected
horizons by conformal flow. More recently, Agostiniani,
Mantegazza, Mazzieri and Oronzio~\cite{AMMO} gave another proof
for a connected horizon using the level sets of its $p$-capacitary
potential.

The argument of Huisken and Ilmanen also applies to surfaces
which are not necessarily minimal. Suppose, for instance, that
$M$ is diffeomorphic to the exterior of a ball in $\R^3$.
If its boundary $\Sigma$ is outer-minimizing, then
\[
    \mk(\Sigma)\leq\adm.
\]
Under the asymptotic assumptions of Huisken and Ilmanen, this
follows from \cite[Theorem~5.8 and Lemma~7.4]{HI}. Hirsch, Miao
and Tam~\cite[Corollary~5.1]{HMT} obtained the same inequality by means
of $p$-harmonic functions. Equality holds for every centered
coordinate sphere in the Schwarzschild manifold.

The distinction between the area of a surface and the least area
of a surface enclosing it already arises in Penrose's argument
(see \cite{JW,Mars}). If $\Sigma$ is not outer-minimizing, the
weak inverse mean curvature flow jumps at the initial time to
the boundary $\Gamma$ of its minimizing hull \cite[Lemma~1.4(iii)]{HI},
and $|\Gamma|_g<|\Sigma|_g$. The same loss of area occurs in the
approach by $p$-harmonic functions. Indeed, combining
\cite[Theorem~1.2]{FM} with \cite[(5.9)]{HMT}, we obtain
\[
    \sqrt{\frac{|\Gamma|_g}{16\pi}}
    \left(1-\frac{\mathcal W(\Sigma)}{16\pi}\right)\leq\adm.
\]
When $\mk(\Sigma)>0$, this estimate is strictly weaker than
$\mk(\Sigma)\leq\adm$.

It is therefore natural to ask when $|\Gamma|_g$ can be replaced
by $|\Sigma|_g$. We show that this holds for every smooth embedded
two-sphere sufficiently far out in an asymptotically flat end of
positive mass and nonnegative scalar curvature, regardless of its area.

Let $x$ be an asymptotic coordinate chart identifying the end with
$\{x\in\R^3:r=|x|>r_{\rm end}\}$. Denote by $\delta$ the Euclidean
metric and by $R=R_g$ the scalar curvature of $g$. Throughout the paper,
unless otherwise stated, we assume that for $r$ sufficiently large,
\begin{equation}\label{afhyp}
 g=\delta+O_2(r^{-q})\quad\text{for some }q>1/2,\qquad R_g\geq0 .
\end{equation}
Here $h=O_j(r^{-p})$ means that $|\partial^i h|\leq Cr^{-p-i}$
for $0\leq i\leq j$ in the above coordinates. We write
$h=o_j(r^{-p})$ if $r^{p+i}|\partial^i h|\to0$ for the same
range of $i$. Note that we impose no decay assumption on the
derivatives of $R_g$. Recall that the ADM mass \cite{ADM} of
the end is given by
\[
 \adm=\frac1{16\pi}\lim_{T\to\infty}\int_{|x|=T}
  \sum_{i,j=1}^3 (\partial_j g_{ij}-\partial_i g_{jj})\,\frac{x^i}{T}\,d\mu_{0,x} .
\]
Here $d\mu_{0,x}$ is the Euclidean area element in the $x$ coordinates.

For a connected closed embedded surface $\Sigma$ in the end, we call
$\rho(\Sigma)=\min_{p\in\Sigma}|x(p)|$ the {\it inner radius} of
$\Sigma$. We say that $\Sigma$ encloses the core if the origin belongs
to the bounded component of $\R^3\setminus x(\Sigma)$. Unless otherwise
specified, we choose the unit normal pointing towards the unbounded
component.
Denote by $\sigma$ the standard metric on $\Sph$.

\begin{samepage}
Our main result is the following.

\begin{thm}\label{pen}
Suppose that \eqref{afhyp} holds and $0<m=\adm<\infty$.
Then there exists $b_{\rm P}>r_{\rm end}$ such that
every smooth embedded two-sphere $\Sigma$ in the end with
$\rho(\Sigma)\geq b_{\rm P}$ satisfies
\begin{equation}\label{exterior}
 \mk(\Sigma)\leq\adm .
\end{equation}
Equality holds if and only if $\Sigma$ encloses
the core and its closed exterior is isometric, as a manifold with
boundary, to
\[
 \left([a,\infty)\times\Sph,\,
       \frac{d\tau^2}{1-2m/\tau}+\tau^2\sigma\right),
 \qquad a=\sqrt{\frac{|\Sigma|_g}{4\pi}}>2m ,
\]
with $\Sigma$ mapped to the sphere $\{\tau=a\}$.
\end{thm}
\end{samepage}

The upper bound in \eqref{exterior} is sharp. Indeed, by Shi,
Wang and Wu \cite[Theorem~2]{SWW}, the Hawking mass of the
coordinate spheres $C_r=\{|x|=r\}$ tends to $m$ as $r\to\infty$.
Hence, for every $b\geq b_{\rm P}$, we have
\[
 \sup_{\rho(\Sigma)\geq b}\mk(\Sigma)=m.
\]

We remark that $\Sigma$ need not enclose the core or be mean-convex.
Note that the restriction on the inner radius is essential. As observed by the author \cite{Wei1} and Koerber \cite{K}, even in Schwarzschild, joining concentric spheres near the horizon
by thin catenoid type necks gives spheres of arbitrarily large area
and Hawking mass. 

In our companion paper entitled \emph{Global Maximizers of the Hawking Mass
in Asymptotically Schwarzschild Manifolds}, we prove the existence
of maximizers for large prescribed areas. Under additional
hypotheses we also prove uniqueness. The estimates for Euclidean
conformal parametrizations and for the total mean curvature in
\lemref{euclid} and \thmref{totalmean} are used in both papers.

\medskip

\noindent{\bf Outline of the proof.}
Suppose that $\rho=\rho(\Sigma)$ is sufficiently large and
$\mk(\Sigma)\geq m$. The key point in this article is to show that $\Sigma$ coincides with the
boundary $\Gamma$ of its strictly outward-minimizing hull.

Write $|\Sigma|_g=4\pi s^2$. We first show that $\Sigma$ encloses
the core even if $s/\rho$ is unbounded. Rescale $\Sigma$ to a
surface $S$ of Euclidean area $4\pi$. Let $H_0$ and $\A_0$ denote
its Euclidean mean curvature and trace-free second fundamental form.
Since $\mathcal W(\Sigma)<16\pi$, \eqref{coarse} and the Gauss--Bonnet
formula give $a=\|\A_0\|_{L^2(S)}=o(1)$.

The total mean curvature of $S$ may still be less than $8\pi$
\cite[Theorem~3]{CEK}. In \thmref{totalmean} we show that
\[
 4\left(\int_S H_0\,d\mu_0-8\pi\right)
 \geq -Ca\|H_0-2\|_{L^{4/3}(S)}^2.
\]
Since $a=o(1)$, we can absorb the possible deficit in the total
mean curvature into the square in the expansion of
$\mathcal W(\Sigma)$, up to an error due to the change of metric.

To see the importance of the exponent $4/3$, recall that in
computing the Hawking mass, the error in the Willmore functional
is multiplied by $s/(32\pi)$. With this exponent, we can bound
the error by $Cs^{-1}\rho^{1-2q}$. Thus the corresponding error
in $\mk(\Sigma)$ tends to zero as $\rho\to\infty$, regardless
of the area of $\Sigma$.

If $\Sigma$ did not enclose the core, \propref{afasy} would give
$\mk(\Sigma)\leq o(1)$, contradicting $\mk(\Sigma)\geq m>0$.

Write $|\Gamma|_g=4\pi b^2$ and
$F_\Gamma=\Gamma\setminus\Sigma$. Since $H_\Gamma=0$ on $F_\Gamma$
and $H_\Gamma=H_\Sigma$ almost everywhere on the contact set, we have
\begin{equation}\label{key}
 \frac{s}{b}\mk(\Gamma)-\mk(\Sigma)
 =\frac{s}{32\pi}\int_{\Sigma\setminus\Gamma}H_\Sigma^2\,d\mu_g\geq0.
\end{equation}
If $b<s$, the bound $\mk(\Gamma)\leq m$ gives only $\mk(\Sigma)\leq(s/b)m$.

To compensate for the loss of area, the key is to estimate $m-\mk(\Gamma)$
from both sides in terms of $|F_\Gamma|_g$. By \lemref{afarea},
$b/s\to1$ as $\rho\to\infty$ and $|\Sigma|_g-|\Gamma|_g\leq C|F_\Gamma|_g$.
Thus \eqref{key} gives $\mk(\Gamma)\geq(b/s)m\geq3m/4$.
Since $\rho(\Gamma)\geq\rho$, we may apply \thmref{afgain}.
Using $H_\Gamma=0$ on $F_\Gamma$, we obtain
\[
 \frac cb|F_\Gamma|_g
 \leq\frac cb\big|\{H_\Gamma\leq c_0/b\}\big|_g
 \leq m-\mk(\Gamma)
 \leq m\left(1-\frac bs\right)
 \leq\frac{Cm}{b^2}|F_\Gamma|_g.
\]
If $|F_\Gamma|_g>0$, then $cb\leq Cm$. This contradicts to $b\geq c_1\rho$
for large $\rho$. Thus $\Gamma=\Sigma$ by \eqref{hullloss}, and
$\mk(\Sigma)=m$. The same estimates also yield $H_\Sigma\geq c_0/s>0$.

To prove the lower bound, we approximate $\Gamma$ by smooth surfaces
$S$. On the exterior of $S$ we take a conformal deformation of $g$ by letting $\widehat g=u^4g$, where $u$
is harmonic and tends to one at infinity. Writing $f=\partial_\nu u$,
we have
\[
 m-\adm(\widehat g)=\frac1{2\pi}\int_S f\,d\mu_g,\qquad
 H_{\widehat g}^2\,d\mu_{\widehat g}=(H_g+4f/u)^2\,d\mu_g.
\]
The decrease in the ADM mass is linear in $f$. In the set where $H_g=0$,
the change in the Willmore integrand is $(f/u)^2$.
Thus, for $S$ of area radius $b_S$, we choose $0\leq f\leq d/b_S$
supported where $|H_g|\leq 2d/b_S$ as in Section~\ref{afdeform}.

Since $S$ need not be outward-minimizing in $\widehat g$, we use
its $1$-capacity in place of its area (\lemref{aflate}).
The trace estimate in Section~\ref{aftrace} gives \eqref{capchange}.
For $d$ small and $b$ large, we absorb the two error terms in
\eqref{deficit} and obtain $m-\mk(\Gamma)\geq cQ_*$, where $Q_*$
is the limit of $\int_S f\,d\mu_g$. By our choice of $f$, this
gives \eqref{afgainineq}.

Finally, we prove rigidity by inverse mean curvature flow in
Section~\ref{rig}.
\medskip

\section{Euclidean estimates for nearly umbilical spheres}\label{conformal}

Let $S$ be a smooth embedded two-sphere in $\R^3$ of area $4\pi$.
We use the subscript $0$ for Euclidean quantities. Let $N$ be the
outward unit normal of $S$ and denote by $A_0$ and $H_0$ the second
fundamental form and the mean curvature with respect to $N$.
Write $\A_0$ for the trace-free part of $A_0$ and set
$a=\|\A_0\|_{L^2(S)}$.

Let $\omega:\Sph\to\R^3$ be the inclusion. We write $\|\cdot\|_p$
for the $L^p$ norm with respect to $d\mu_0$ on $S$ and $d\sigma$
on $\Sph$. On $\Sph$, Sobolev norms are taken with respect to
$\sigma$ and orthogonality is understood in $L^2(d\sigma)$.

\medskip

\subsection{Conformal parametrizations}

In Section~\ref{afnon} we shall apply the following estimates to
$S=L^{-1}\Sigma$, where $L$ is the Euclidean area radius of $\Sigma$.
To estimate the total mean curvature of $S$, we need to control
the $W^{2,4/3}$ distance of a conformal parametrization from a
translate of $\omega$ in terms of $\|H_0-2\|_{L^{4/3}(S)}$.

\begin{lem}\label{euclid}
If $a$ is sufficiently small, then $S$ admits a conformal parametrization
$\Phi_L:\Sph\to S$ preserving the outward orientation. We may write
$\Phi_L=c_L+\omega+\psi$, where $c_L\in\R^3$ and
\begin{equation}\label{chart}
 \Phi_L^*\delta=e^{2v_L}\sigma,\qquad
 \|\psi\|_{W^{2,2}}+\|v_L\|_\infty\leq Ca .
\end{equation}
Moreover, 
\begin{equation}\label{two}
 \|\psi\|_{W^{2,4/3}(\Sph)}+\|\A_0\|_{L^{4/3}(S)}
 \leq C\|H_0-2\|_{L^{4/3}(S)}.
\end{equation}
\end{lem}

\begin{proof}
We first choose a conformal parametrization satisfying
\eqref{chart} and a suitable orthogonality condition. We then use
the mean curvature equation to prove \eqref{two} for the same
parametrization.

\hypersetup{bookmarksdepth=3}
\newcommand{\euclidstep}[2]{%
  \par
  \noindent\pdfbookmark[3]{Step #1. #2}{euclid.step.#1}%
  {\bf Step~#1. #2.}}
\euclidstep{1}{The initial conformal parametrization}
For $a$ sufficiently small, let $\widetilde\Phi:\Sph\to S$ be the
conformal parametrization given by De Lellis and M\"uller
\cite[Theorem~1.1]{DLM}. Applying (2) and (4) of \cite{DLM2} to
the same parametrization (see also \cite{DLMerr}), we may write
$\widetilde\Phi=c_*+U$, where $c_*\in\R^3$ and
\begin{equation}\label{initialchart}
 \widetilde\Phi^*\delta=e^{2\widetilde v}\sigma,\qquad
 \|U-\omega\|_{W^{2,2}}+\|\widetilde v\|_\infty\leq Ca .
\end{equation}
Here we used $|\widetilde v|\leq 2|e^{\widetilde v}-1|$ since
$\|e^{\widetilde v}-1\|_\infty\leq Ca\leq1/2$.

We claim that $\widetilde\Phi$ preserves the outward orientation
of $S$. By \eqref{initialchart} and Sobolev embedding, we have
$\|U-\omega\|_\infty<1$ for $a$ sufficiently small. Hence
\[
 |(1-t)\omega+tU|\geq 1-t\|U-\omega\|_\infty>0
 \qquad\text{for all }t\in[0,1].
\]
It follows that $U/|U|$ is homotopic to the identity map of
$\Sph$ and thus has degree one.

Let $\Omega$ be the bounded domain enclosed by $S$ and define
\[
 P:S\to\Sph,\qquad P(x)=\frac{x-c_*}{|x-c_*|}.
\]
Since $P\circ\widetilde\Phi=U/|U|$, we have
\[
 1=\deg(P\circ\widetilde\Phi)
  =\deg P\cdot\deg\widetilde\Phi.
\]
With respect to the outward orientation of $S$, we have
$\deg P=1$ if $c_*\in\Omega$ and $\deg P=0$ otherwise.
Consequently, $c_*\in\Omega$ and $\deg\widetilde\Phi=1$,
which proves the claim.

\euclidstep{2}{Translations and conformal Killing fields}
In Step~3, we shall choose the center $c_L$ and the conformal
parametrization $\Phi_L$ so that $\psi$ is orthogonal to all
constant vectors and conformal Killing fields on $\Sph$.
We first recall some properties of conformal Killing fields.

Let $\nabla$ be the Levi-Civita connection of $\sigma$. For a
tangent vector field $Z$ on $\Sph$, the conformal Killing operator
is given by
\[
 (\cC Z)_{ij}=\nabla_i Z_j+\nabla_j Z_i-(\diver_\sigma Z)\sigma_{ij},
 \qquad \diver_\sigma Z=\nabla^i Z_i .
\]
Denote by $\cK=\ker\cC$ the space of conformal Killing fields and
by $\Delta_B=\tr_\sigma\nabla^2$ the rough Laplacian on tangent
fields. Since $\Ric_\sigma=\sigma$, we have
$\nabla^i\nabla_j Z_i=\nabla_j\diver_\sigma Z+Z_j$. Thus
\begin{equation}\label{ckdiv}
 (\diver_\sigma\cC Z)_j=\nabla^i(\cC Z)_{ij}
 =\big((\Delta_B+1)Z\big)_j .
\end{equation}
Multiplying both sides of \eqref{ckdiv} by $-2Z^j$ and integrating
by parts, we obtain
\begin{equation}\label{ck}
 -2\int Z\cdot(\Delta_B+1)Z\dSph
 =2\int \nabla^i Z^j(\cC Z)_{ij}\dSph
 =\int|\cC Z|^2\dSph .
\end{equation}
Here $2\nabla^iZ^j(\cC Z)_{ij}=|\cC Z|^2$ since $\cC Z$ is
symmetric and trace-free.
It follows from \eqref{ckdiv} and \eqref{ck} that
$\ker(\Delta_B+1)=\cK$.

We next decompose a constant vector $b\in\R^3$ into its normal
and tangential parts on $\Sph$. For maps from $\Sph$ into $\R^3$,
let $D$ denote covariant differentiation of the Cartesian components
with respect to $\sigma$ and put $\Delta_\sigma=\tr_\sigma D^2$.
Since
\begin{equation}\label{inclusion}
 D^2\omega=-\sigma\omega,\qquad \Delta_\sigma\omega=-2\omega ,
\end{equation}
we have $\nabla^2(b\cdot\omega)=-(b\cdot\omega)\sigma$. Thus the
tangential part $\nabla(b\cdot\omega)$ of $b$ belongs to $\cK$.
Let $\mathcal P$ be the space spanned by the constant maps into
$\R^3$ and the fields in $\cK$. Since
$b=\nabla(b\cdot\omega)+(b\cdot\omega)\omega$, we obtain the
orthogonal decomposition
\begin{equation}\label{kernelspace}
 \mathcal P=\{(b\cdot\omega)\omega:b\in\R^3\}\oplus\cK .
\end{equation}

\euclidstep{3}{The choice of center and conformal coordinates}
We shall see in Step~5 that $\mathcal P$ is the kernel of the
linearized mean curvature equation. We therefore choose $c_L$
and $\Phi_L$ so that $\psi\perp\mathcal P$.
For a related normalization obtained by minimizing the $L^2$
distance to $\omega$ over translations and M\"obius transformations,
see Bi and Zhou \cite[Lemmas~2.1--2.3]{BZcmc}.

For $T\in\cK$, let $\varphi_T$ be the flow
generated by $T$. Then $\varphi_T$ is conformal and
$\varphi_T^{-1}=\varphi_{-T}$. We seek $b\in\R^3$ and $T\in\cK$
such that
\begin{equation}\label{moments}
 \int_{\Sph}(U\circ\varphi_T-b-\omega)\cdot Y\dSph=0
 \qquad\text{for all }Y\in\mathcal P .
\end{equation}
We regard the left-hand side of \eqref{moments} as a map of
$(U,b,T)$ into the dual of $\mathcal P$. To see that this map
is smooth for $U\in L^2(\Sph,\R^3)$, we change variables and obtain
\[
 \int_{\Sph}(U\circ\varphi_T)\cdot Y\dSph
 =\int_{\Sph}U\cdot(Y\circ\varphi_{-T})
                 \operatorname{Jac}_\sigma(\varphi_{-T})\dSph .
\]
Since $Y$ is smooth, $(Y\circ\varphi_{-T})
\operatorname{Jac}_\sigma(\varphi_{-T})$ depends smoothly on $T$
in $L^2$. In particular, differentiation with respect to $T$
does not require differentiating $U$.

At $(U,b,T)=(\omega,0,0)$, \eqref{moments} holds. Since
$\left.\frac{d}{dt}\right|_{t=0}\omega\circ\varphi_{tT}=T$,
the derivative with respect to $(b,T)$ at this point is
$(b,T)\mapsto-b+T$, where we identify $\mathcal P$ with its
$L^2$ dual.
This map is onto by the definition of $\mathcal P$. It is injective
since a constant vector tangent to $\Sph$ everywhere must vanish.
By the implicit function theorem, for $U$ sufficiently close to
$\omega$ in $L^2$, \eqref{moments} has a unique solution
$(b(U),T(U))$ near $(0,0)$, depending smoothly on $U$.
Since $b(\omega)=0$ and $T(\omega)=0$, the mean value inequality gives
\[
 |b|+\|T\|_2\leq C\|U-\omega\|_2 .
\]
Since all norms on the finite-dimensional space $\cK$ are equivalent,
we obtain from \eqref{initialchart} that
\begin{equation}\label{flowbound}
 |b|+\|T\|_{C^3}\leq C\|U-\omega\|_2\leq C'a .
\end{equation}

Now, we set 
\[c_L=c_*+b,\quad \Phi_L=\widetilde\Phi\circ\varphi_T,\quad
\psi=\Phi_L-c_L-\omega.\] By
\eqref{moments}, $\psi\perp\mathcal P$. Writing $\varphi_T^*\sigma=e^{2u_T}\sigma$,
we obtain $\Phi_L^*\delta=e^{2v_L}\sigma$ with
\begin{equation}\label{reparam}
 \psi=(U-\omega)\circ\varphi_T+\omega\circ\varphi_T-\omega-b,\qquad
 v_L=\widetilde v\circ\varphi_T+u_T .
\end{equation}
Since $\varphi_0=\Id$ and $e^{2u_T}=\operatorname{Jac}_\sigma\varphi_T$,
the smooth dependence of the flow on $T$ and \eqref{flowbound} give
$\|\omega\circ\varphi_T-\omega\|_{C^2}+\|u_T\|_\infty\leq Ca$.
For $V=U-\omega$, the chain rule gives
\[
 |D^2(V\circ\varphi_T)|
 \leq C\big(|D^2V|+|DV|\big)\circ\varphi_T .
\]
Since $|D\varphi_T|$ and $\operatorname{Jac}_\sigma(\varphi_{-T})$
are uniformly bounded, we have \begin{equation}\label{composition}
 \|(U-\omega)\circ\varphi_T\|_{W^{2,2}}
 \leq C\|U-\omega\|_{W^{2,2}} .
\end{equation}
Applying \eqref{initialchart}, \eqref{flowbound} and
\eqref{composition} to \eqref{reparam}, we obtain \eqref{chart}.

\euclidstep{4}{The mean curvature equation in conformal coordinates}
Let $n=N\circ\Phi_L$ and $F=(H_0-2)\circ\Phi_L$. In a local
orthonormal frame $e_1,e_2$ with $e_1\times e_2=\omega$, set
\begin{equation}\label{cross}
 \psi_i=D_{e_i}\psi,\qquad U_1=\psi_1\times e_2+e_1\times\psi_2,
 \qquad U_2=\psi_1\times\psi_2 .
\end{equation}
The vectors $U_1$ and $U_2$ are the coefficients of $t$ and $t^2$
in $(e_1+t\psi_1)\times(e_2+t\psi_2)$. Since this product is
unchanged under an oriented orthonormal change of frame, $U_1$
and $U_2$ are well defined on $\Sph$. By conformality and the
choice of orientation,
\begin{equation}\label{normalchart}
 e^{2v_L}n=(e_1+\psi_1)\times(e_2+\psi_2)=\omega+U_1+U_2 .
\end{equation}
The mean curvature equation is
$\Delta_{\Phi_L^*\delta}\Phi_L=-(2+F)n$. Since
$\Delta_{\Phi_L^*\delta}=e^{-2v_L}\Delta_\sigma$, it follows
from \eqref{inclusion} and \eqref{normalchart} that
\[
 \Delta_\sigma\psi-2\omega
 =-2(\omega+U_1+U_2)-Fe^{2v_L}n .
\]
This yields
\begin{equation}\label{meanchart}
 \mathcal L_0\psi:=\Delta_\sigma\psi+2U_1=-Fe^{2v_L}n-2U_2 .
\end{equation}

We shall need two consequences of \eqref{chart} in the proof of
\thmref{totalmean}. By \eqref{normalchart},
\[
 e^{2v_L}n-\omega=\psi_1\times(e_2+\psi_2)+e_1\times\psi_2 .
\]
By \eqref{chart}, we have
\[
 |e_2+\psi_2|=e^{v_L}\leq C,\qquad
 |e^{2v_L}-1|\leq|e^{2v_L}n-\omega|.
\]
Hence
\begin{equation}\label{normalbound}
 |n-\omega|\leq 2|e^{2v_L}n-\omega|\leq C|D\psi| .
\end{equation}
Moreover, by \eqref{chart}, \eqref{cross} and Sobolev embedding,
\[\|\mathcal L_0\psi\|_2\leq Ca,\quad
\|U_2\|_2\leq C\|D\psi\|_4^2\leq Ca^2.\] Hence \eqref{meanchart} gives
\begin{equation}\label{fbound}
 \|Fe^{2v_L}\|_2\leq\|\mathcal L_0\psi\|_2+2\|U_2\|_2\leq Ca .
\end{equation}

\euclidstep{5}{The kernel of the linearized operator and an elliptic estimate}
The expression $\mathcal L_0\psi=\Delta_\sigma\psi+2U_1$ in
\eqref{meanchart} is defined for any smooth map $\psi:\Sph\to\R^3$.
To determine its kernel, write $\psi=f\omega+Z$, where
$f=\psi\cdot\omega$ and $Z$ is tangent to $\Sph$. Since
$D_{e_i}Z=\nabla_{e_i}Z-(Z\cdot e_i)\omega$, we have
\[
 \psi_i=f e_i+\nabla_{e_i}Z+(e_i(f)-Z\cdot e_i)\omega .
\]
Substituting into \eqref{cross} and using $\omega\times e_2=-e_1$
and $e_1\times\omega=-e_2$, we obtain
\begin{equation}\label{lineararea}
 \begin{aligned}
 U_1&=\sum_{i=1}^2\big(f+\langle\nabla_{e_i}Z,e_i\rangle\big)\omega
       -\sum_{i=1}^2\big(e_i(f)-Z\cdot e_i\big)e_i\\
    &=(2f+\diver_\sigma Z)\omega-\nabla f+Z .
 \end{aligned}
\end{equation}
A direct computation shows that
\[
 \Delta_\sigma Z
  =\Delta_B Z-Z-2(\diver_\sigma Z)\omega .
\]
Note that by \eqref{inclusion},
\[\Delta_\sigma(f\omega)=(\Delta_\sigma f-2f)\omega+2\nabla f.\]
Hence
\begin{equation}\label{splitting}
 \mathcal L_0\psi=((\Delta_\sigma+2)f)\omega+(\Delta_B+1)Z .
\end{equation}
The two terms on the right are normal and tangent to $\Sph$,
respectively. The kernel of $\Delta_\sigma+2$ consists of the
first spherical harmonics $f=b\cdot\omega$, $b\in\R^3$, and
$\ker(\Delta_B+1)=\cK$ by \eqref{ckdiv} and \eqref{ck}.
Thus \eqref{kernelspace} and \eqref{splitting} give
$\ker\mathcal L_0=\mathcal P$ (see also \cite[(138) and Lemma~9.2]{CM}).

Let $\ell=4/3$. We claim that for every
$\zeta\in W^{2,\ell}(\Sph,\R^3)$ with $\zeta\perp\mathcal P$,
\begin{equation}\label{coercive}
 \|\zeta\|_{W^{2,\ell}}\leq C\|\mathcal L_0\zeta\|_\ell .
\end{equation}
Otherwise, there exist $\zeta_i\perp\mathcal P$ with
$\|\zeta_i\|_{W^{2,\ell}}=1$ and $\mathcal L_0\zeta_i\to0$ in $L^\ell$.
Passing to a subsequence, we may assume that $\zeta_i$ converges
to $\zeta$ weakly in $W^{2,\ell}$ and strongly in $L^\ell$.
Then $\mathcal L_0\zeta=0$ in the weak sense. By elliptic regularity,
$\zeta$ is smooth and hence belongs to $\mathcal P$. For every
$Y\in\mathcal P$, we have $Y\in L^4$, so the strong convergence
in $L^{4/3}$ gives $\int_{\Sph}\zeta\cdot Y\dSph=0$.
Thus $\zeta=0$.

By \eqref{cross} and \eqref{meanchart}, in a smooth local oriented
orthonormal frame $e_1,e_2$ on $\Sph$, we have
\[
 \mathcal L_0\zeta_i-\Delta_\sigma\zeta_i
 =2\big(D_{e_1}\zeta_i\times e_2+e_1\times D_{e_2}\zeta_i\big).
\]
Thus the second-order part of $\mathcal L_0$
is $\Delta_\sigma$ acting on each component of $\zeta_i$.
The standard $W^{2,\ell}$ estimate for this elliptic system on
$\Sph$ gives
\[
 1=\|\zeta_i\|_{W^{2,\ell}}
 \leq C\big(\|\mathcal L_0\zeta_i\|_\ell+\|\zeta_i\|_\ell\big)\longrightarrow0 .
\]
This is a contradiction and we prove \eqref{coercive}.

\euclidstep{6}{The estimates for the parametrization and curvature}
We return to the parametrization chosen in Step~3. By
\eqref{moments},  $\psi=(\Phi_L-c_L-\omega)\perp\mathcal P$.
By \eqref{meanchart}, we obtain
\begin{equation}\label{psiest}
 \|\psi\|_{W^{2,\ell}}\leq C\big(\|Fe^{2v_L}n\|_\ell+\|U_2\|_\ell\big).
\end{equation}
By \eqref{chart}, we have
\begin{equation}\label{fnorm}
 \|Fe^{2v_L}n\|_\ell^\ell
 =\int_{\Sph}|F|^\ell e^{2(\ell-1)v_L}\,\Phi_L^*d\mu_0
 \leq C\|H_0-2\|_{L^\ell(S)}^\ell .
\end{equation}
 By \eqref{cross} and
H\"older's inequality, we derive
\begin{equation}\label{quadratic}
 \|U_2\|_{4/3}\leq\|D\psi\|_2\|D\psi\|_4
             \leq Ca\|\psi\|_{W^{2,4/3}},
\end{equation}
where we have used $\|D\psi\|_2\leq Ca$ from
\eqref{chart} and the Sobolev embedding
$W^{2,4/3}\hookrightarrow W^{1,4}$. Substituting \eqref{fnorm} and \eqref{quadratic} into
\eqref{psiest} yields
\[
 (1-Ca)\|\psi\|_{W^{2,\ell}}\leq C\|H_0-2\|_{L^\ell(S)} .
\]
Taking $a$ sufficiently small so that $Ca\leq1/2$, we conclude that
\begin{equation}\label{psibound}
 \|\psi\|_{W^{2,\ell}}\leq C\|H_0-2\|_{L^\ell(S)} .
\end{equation}

It remains to estimate $\A_0$. For tangent vector fields $X,Y$
on $\Sph$, differentiating $n\cdot D_Y\Phi_L=0$ in the direction
$X$ gives
\[
 (\Phi_L^*A_0)(X,Y)=D_Xn\cdot D_Y\Phi_L
                  =-n\cdot D^2\Phi_L(X,Y),
\]
since $D_{\nabla_XY}\Phi_L$ is tangent to $S$. By \eqref{inclusion},
\[
 \Phi_L^*A_0=(n\cdot\omega)\sigma-n\cdot D^2\psi .
\]
For a symmetric two-tensor $B$ on $\Sph$, its trace-free part
$B^{\tf}=B-\tfrac12(\tr_\sigma B)\sigma$ is unchanged when $\sigma$
is replaced by $e^{2v_L}\sigma$, since
$(\tr_{e^{2v_L}\sigma}B)e^{2v_L}\sigma=(\tr_\sigma B)\sigma$.
Taking the trace-free part, we obtain
\begin{equation}\label{pullback}
 \Phi_L^*\A_0=-(n\cdot D^2\psi)^{\tf},\qquad
 |\Phi_L^*\A_0|_\sigma\leq |D^2\psi| .
\end{equation}
Since \[|\Phi_L^*\A_0|_{\Phi_L^*\delta}
=e^{-2v_L}|\Phi_L^*\A_0|_\sigma\quad\text{and}\quad
\Phi_L^*d\mu_0=e^{2v_L}d\sigma,\] 
it follows from
\eqref{chart}, \eqref{psibound} and \eqref{pullback} that
\[
 \begin{aligned}
 \|\A_0\|_{L^\ell(S)}^\ell
 &=\int_{\Sph}|\Phi_L^*\A_0|_\sigma^\ell e^{2(1-\ell)v_L}\dSph\\
 &\leq C\|D^2\psi\|_\ell^\ell
 \leq C\|H_0-2\|_{L^\ell(S)}^\ell .
 \end{aligned}
\]
This proves \eqref{two}.
\end{proof}
\medskip

\subsection{A quantitative lower bound for the total mean curvature}\label{square}

Let $M_0=\int_S H_0\,d\mu_0$ be the total mean curvature of $S$.
For $C^1$ perturbations of the unit sphere with $|S|_0=4\pi$,
Chodosh and Eichmair \cite[Proposition~E.4]{CE} proved that
$M_0-8\pi\geq-o(1)a^2$. On the other hand, the examples of Chodosh,
Eichmair and Koerber \cite[Theorem~3]{CEK}, rescaled to have area
$4\pi$, show that $M_0-8\pi$ can be negative even for smooth radial
graphs arbitrarily close to the unit sphere in $W^{2,2}$.

\begin{thm}\label{totalmean}
Let $S$ be a smooth embedded two-sphere in $\R^3$ with $|S|_0=4\pi$.
If $a=\|\A_0\|_{L^2(S)}$ is sufficiently small, then
\begin{equation}\label{keep}
 4(M_0-8\pi)\geq -Ca\|H_0-2\|_{L^{4/3}(S)}^2.
\end{equation}
\end{thm}

\begin{proof}
Let $\Phi_L=c_L+\omega+\psi$ be the conformal parametrization
given by \lemref{euclid}. As in the proof of \lemref{euclid},
we write
\[
 \psi=f\omega+Z,\qquad n=N\circ\Phi_L,\qquad
 F=(H_0-2)\circ\Phi_L,
\]
where $f=\langle\psi,\omega\rangle$ and $Z$ is tangent to $\Sph$.
For simplicity, we omit $d\sigma$ in integrals over $\Sph$.

\hypersetup{bookmarksdepth=3}
\newcommand{\meanstep}[2]{%
  \par
  \noindent\pdfbookmark[3]{Step #1. #2}{mean.step.#1}%
  {\bf Step~#1. #2.}}
\meanstep{1}{The area constraint and the mean curvature equation}
By \eqref{chart}, $|D\Phi_L|^2=2e^{2v_L}$. Hence
$\int|D\Phi_L|^2=2|S|_0=8\pi=\int|D\omega|^2$.
Expanding $|D\Phi_L|^2$ and integrating by parts using
$\Delta_\sigma\omega=-2\omega$ in \eqref{inclusion}, we obtain
\begin{equation}\label{areamoment}
 0=2\int\langle D\omega,D\psi\rangle_\sigma+\int|D\psi|^2
   =4\int f+\int|D\psi|^2 ,
\end{equation}
where $\langle D\omega,D\psi\rangle_\sigma
=\sum_{i=1}^2 D_{e_i}\omega\cdot D_{e_i}\psi$ in a local
orthonormal frame $e_1,e_2$ on $\Sph$.

Since $\Phi_L^*d\mu_0=e^{2v_L}d\sigma$ and $|S|_0=4\pi$, we have
\begin{subequations}
\begin{equation}\label{totaldecomposition}
 M_0-8\pi=\int Fe^{2v_L}
 =\int Fe^{2v_L}(n\cdot\omega)+\tfrac12\int Fe^{2v_L}|n-\omega|^2 ,
\end{equation}
where we used $1-n\cdot\omega=\tfrac12|n-\omega|^2$.
To compute the integral containing $n\cdot\omega$, we take the
inner product of \eqref{meanchart} with $\omega$ and integrate
over $\Sph$. By \eqref{splitting},
\begin{equation}\label{1325}
 2\int f=\int(\Delta_\sigma+2)f
        =-\int Fe^{2v_L}(n\cdot\omega)-2\int\omega\cdot U_2 .
\end{equation}
\end{subequations}

\meanstep{2}{An identity for the total mean curvature}
To evaluate the term involving $U_2$ in \eqref{1325}, consider
the one-form $\lambda(V)=\omega\cdot(\psi\times D_V\psi)$ on $\Sph$.
In a local oriented orthonormal frame $e_1,e_2$,
\[
 d\lambda(e_1,e_2)=e_1(\lambda(e_2))-e_2(\lambda(e_1))-\lambda([e_1,e_2]).
\]
Since $D$ acts on the Cartesian components of $\psi$, we have
$[D_{e_1},D_{e_2}]\psi=D_{[e_1,e_2]}\psi$. Thus the second derivatives
of $\psi$ cancel, and \eqref{cross} gives
\begin{equation}\label{dform}
 \begin{aligned}
 d\lambda(e_1,e_2)
 &=e_1\cdot(\psi\times\psi_2)-e_2\cdot(\psi\times\psi_1)
       +2\omega\cdot U_2\\
 &=\psi\cdot(\psi_2\times e_1-\psi_1\times e_2)+2\omega\cdot U_2\\
 &=-\psi\cdot U_1+2\omega\cdot U_2 .
 \end{aligned}
\end{equation}
Integrating \eqref{dform} over $\Sph$ and applying Stokes' theorem,
we obtain
\begin{equation}\label{stokes}
 2\int\omega\cdot U_2=\int\psi\cdot U_1 .
\end{equation}
Substituting \eqref{areamoment} and \eqref{stokes} into \eqref{1325}
and using $\mathcal L_0\psi=\Delta_\sigma\psi+2U_1$, we obtain
by integration by parts
\begin{equation}\label{normalmoment}
 \int Fe^{2v_L}(n\cdot\omega)
 =\tfrac12\int |D\psi|^2-\int\psi\cdot U_1
 =-\tfrac12\int\psi\cdot\mathcal L_0\psi .
\end{equation}
Combining \eqref{totaldecomposition} and \eqref{normalmoment} gives
\begin{equation}\label{masssplit}
 4(M_0-8\pi)=-2\int\psi\cdot\mathcal L_0\psi
              +2\int Fe^{2v_L}|n-\omega|^2 .
\end{equation}

\meanstep{3}{The lower bound for the total mean curvature}
Let $\bar f=(4\pi)^{-1}\int f$. Since the first positive eigenvalue
of $-\Delta_\sigma$ is $2$, we have
\[
 \int|\nabla f|^2\geq 2\int(f-\bar f)^2
 =2\int f^2-8\pi\bar f^2 .
\]
It follows from \eqref{ck} and \eqref{splitting} that
\begin{equation}\label{poincare}
 -\int\psi\cdot\mathcal L_0\psi
 =\int(|\nabla f|^2-2f^2)+\tfrac12\int|\cC Z|^2
 \geq-8\pi\bar f^2 .
\end{equation}
By \eqref{areamoment}, H\"older's inequality and \eqref{chart},
\begin{equation}\label{averagebound}
 16\pi|\bar f|=\|D\psi\|_2^2
 \leq (4\pi)^{1/4}\|D\psi\|_2\|D\psi\|_4
 \leq Ca\|D\psi\|_4 .
\end{equation}
Moreover, by \eqref{normalbound} and \eqref{fbound},
\begin{equation}\label{normalerror}
 2\left|\int Fe^{2v_L}|n-\omega|^2\right|
 \leq 2\|Fe^{2v_L}\|_2\|n-\omega\|_4^2\leq Ca\|D\psi\|_4^2 .
\end{equation}
Combining \eqref{masssplit} with \eqref{poincare}--\eqref{normalerror},
we obtain
\[
 4(M_0-8\pi)\geq-16\pi\bar f^2-Ca\|D\psi\|_4^2
              \geq-C(a^2+a)\|D\psi\|_4^2 .
\]
By Sobolev embedding and \eqref{two},
\[
 \|D\psi\|_{L^4(\Sph)}
 \leq C\|\psi\|_{W^{2,4/3}(\Sph)}
 \leq C'\|H_0-2\|_{L^{4/3}(S)} .
\]
Since $a\leq1$, this proves \eqref{keep}.
\end{proof}

\medskip
\section{The Hawking mass of spheres near infinity}\label{afnon}
The main task of this section is to seek an upper bound
for $\mk(\Sigma)$ whether or not $\Sigma$ encloses the core. We do
not assume that the area radius is comparable to the inner radius.

Decreasing $q$ if necessary, we assume $1/2<q<1$ in the sequel.
For a closed surface $S$, let $\mathcal W_h(S)$ and $\mk^h(S)$
denote its Willmore functional and Hawking mass with respect to
the metric $h$. Set $s_h(S)=\sqrt{|S|_h/(4\pi)}$. Then
\[
 \mk^h(S)=\frac{s_h(S)}{32\pi}\big(16\pi-\mathcal W_h(S)\big).
\]
For $h=g$ we also write $\mathcal W(S)$ and $\mk(S)$.

\medskip

\subsection{Local area and comparison of metrics}\label{localarea}

Let $\Sigma$ be a smooth embedded two-sphere in the end. We identify
$\Sigma$ with $x(\Sigma)$ and write $\rho=\rho(\Sigma)$,
$s=s_g(\Sigma)$ and $L=(|\Sigma|_0/(4\pi))^{1/2}$.
Throughout this section we take $\rho$ sufficiently large.
In the coordinates $y=x/L$, set
\[
 S=L^{-1}\Sigma,\qquad (G_L)_{ij}(y)=g_{ij}(Ly),\qquad h_L=G_L-\delta .
\]
Denote by $d\mu_{0,x}$ and $d\mu_0$ the Euclidean area elements on
$\Sigma$ and $S$, respectively. The Euclidean outward unit normal
$N$ is the same at $y\in S$ and $Ly\in\Sigma$.
For the dilation $\iota_L(y)=Ly$ we have
$\iota_L^*g=L^2G_L$. Hence
\[
 H_{G_L}=L H_g\circ\iota_L,\qquad
 \iota_L^*d\mu_g=L^2d\mu_{G_L},\qquad
 \iota_L^*d\mu_{0,x}=L^2d\mu_0 .
\]
In particular, $|S|_0=4\pi$, $|S|_{G_L}=4\pi(s/L)^2$ and
$\mathcal W_{G_L}(S)=\mathcal W_g(\Sigma)$.
For brevity, write $\mathcal W_g=\mathcal W_g(\Sigma)$ and
$\mathcal W_0=\mathcal W_\delta(S)$. We use the notation of
Section~\ref{conformal} for $A_0$, $H_0$, $\A_0$ and $a$ on $S$.

Since $L/\rho$ need not be bounded, we first estimate the area
of $\Sigma$ in each annulus $\{T\leq r<2T\}$. Denote by $B_t(z)$
the Euclidean ball of radius $t$ centered at $z$.
Letting the outer radius tend to infinity in Simon's
estimate \cite[(1.3)]{Simon}, we obtain, for any $y_*\in\R^3$ and $t>0$,
\begin{equation}\label{ball}
 |S\cap B_t(y_*)|_0\leq Ct^2\mathcal{W}_0.
\end{equation}
By taking $y_*=0$ and $t=2T/L$ in \eqref{ball}, we have
\[
 |\Sigma\cap\{T\leq r<2T\}|_0
 \leq L^2|S\cap B_{2T/L}(0)|_0\leq C\mathcal{W}_0T^2.
\]
Choosing $T=2^j\rho$ yields
\begin{equation}\label{we}
 \int_\Sigma r^{-\gamma}\,d\mu_{0,x}
 \leq C\mathcal{W}_0\sum_{j\geq0}(2^j\rho)^{2-\gamma}
 \leq C_\gamma\mathcal{W}_0\rho^{2-\gamma},
 \qquad \gamma>2.
\end{equation}

Note that the area elements in $\mathcal W_0$ and $\mathcal{W}_g$ are different. In order to compare these two Willmore functionals, we introduce the following notation. For any ambient metric $Q$, set
\[
 \cH(Q)=H_Q\left(\frac{d\mu_Q}{d\mu_0}\right)^{1/2},
 \qquad\text{so that}\qquad
 \cH(Q)^2\,d\mu_0=H_Q^2\,d\mu_Q .
\]
Thus $\mathcal W_0=\|H_0\|_2^2$ and $\mathcal W_g=\|\cH(G_L)\|_2^2$,
where both norms are taken with respect to $d\mu_0$.
To compare $\mathcal W_g$ with $\mathcal W_0$, it suffices to
estimate $\|\cH(G_L)-H_0\|_2$.

We first express $\cH(Q)$ in terms of $A_0$ and the first derivatives
of $Q$. We identify $Q$ with its matrix in the $y$ coordinates.
Since $Q(Q^{-1}N,V)=N\cdot V$ for every $V\in\R^3$, the outward
unit normal to $S$ with respect to $Q$ is
\[
 \nu_Q=\frac{Q^{-1}N}{\sqrt{N\cdot Q^{-1}N}} .
\]

Let $e_1,e_2$ be a local Euclidean orthonormal frame on $S$ and
set $\Gamma_Q=\nabla^Q-\nabla^\delta$. By the Euclidean Gauss formula,
\[
 \nabla^\delta_{e_i}e_j
 =\sum_{k=1}^2\langle\nabla^\delta_{e_i}e_j,e_k\rangle e_k
   -(A_0)_{ij}N .
\]
Since $Q(e_k,\nu_Q)=0$ for $k=1,2$, we obtain
\[
 \begin{aligned}
 (A_Q)_{ij}
 &=-Q(\nabla^Q_{e_i}e_j,\nu_Q)\\
 &=-Q(\nabla^\delta_{e_i}e_j,\nu_Q)-Q(\Gamma_Q(e_i,e_j),\nu_Q)\\
 &=Q(N,\nu_Q)(A_0)_{ij}-Q(\Gamma_Q(e_i,e_j),\nu_Q).
 \end{aligned}
\]
Denote by $\bar Q=(Q(e_i,e_j))$ the induced metric in this frame
and write $(\bar Q^{ij})=\bar Q^{-1}$. Taking the trace of $A_Q$
with respect to $\bar Q$ and using
$d\mu_Q=(\det\bar Q)^{1/2}d\mu_0$, we obtain
\begin{subequations}
\begin{equation}\label{metricmean}
 H_Q=\sum_{i,j=1}^2\bar Q^{ij}(A_Q)_{ij},\qquad
 \cH(Q)=(\det\bar Q)^{1/4}H_Q .
\end{equation}

In the Cartesian coordinates $y$, the components of $\Gamma_Q$
depend linearly on the first derivatives $\partial_y Q$ of $Q$.
Substituting the expression for $A_Q$
into \eqref{metricmean}, we may therefore write
\begin{equation}\label{metricform}
 \cH(Q)=\mathsf B_1(Q)A_0+\mathsf B_2(Q)\partial_y Q .
\end{equation}
The linear maps $\mathsf B_i(Q)$ depend smoothly on $Q$. Hence $\mathsf B_i$ and their first two derivatives with
respect to $Q$ are uniformly bounded when $Q$ is close to $\delta$.

Evaluating \eqref{metricform} at $G_L=\delta+h_L$
and at $\delta$ and subtracting, we obtain
\[
 \cH(G_L)-H_0
 =\big(\mathsf B_1(G_L)-\mathsf B_1(\delta)\big)A_0
  +\mathsf B_2(G_L)\partial_y h_L .
\]
By the mean value theorem,
\begin{equation}\label{metricerror}
 |\cH(G_L)-H_0|\leq C\big(|h_L||A_0|+|\partial_y h_L|\big).
\end{equation}
\end{subequations}

By \eqref{afhyp}, $|h_L|\leq Cr^{-q}$ and
$|\partial_y h_L|\leq CLr^{-1-q}$, where $r=L|y|$.
By \eqref{we},
we obtain
\[
 \|\partial_y h_L\|_2^2
 \leq CL^2\int_\Sigma r^{-2-2q}L^{-2}\,d\mu_{0,x}
 \leq C\rho^{-2q}\mathcal W_0 .
\]
Note that 
$2a^2=\mathcal W_0-16\pi$. 
It follows from \eqref{metricerror} that
\[
 \left|\sqrt{\mathcal W_g}-\sqrt{\mathcal W_0}\right|
 \leq\|\cH(G_L)-H_0\|_2\leq C\rho^{-q}\sqrt{\mathcal W_0}.
\]
Moreover, $|d\mu_{G_L}/d\mu_0-1|\leq C|h_L|$. Hence $|(s/L)^2-1|\leq C\rho^{-q}$.
Consequently,
\begin{equation}\label{coarse}
 |\mathcal W_g-\mathcal W_0|\leq C\rho^{-q}\mathcal W_0,\qquad
 |s/L-1|\leq C\rho^{-q}.
\end{equation}

Set
\[
 D_0=\|h_L\|_4+\|\partial_y h_L\|_{4/3}.
\]
Suppose now that $\mathcal W_g\leq16\pi$. By \eqref{coarse},
\[
 16\pi\leq\mathcal W_0\leq\frac{16\pi}{1-C\rho^{-q}}
 \leq16\pi+C'\rho^{-q}.
\]
Hence $\|A_0\|_2\leq C$ and $2a^2=\mathcal W_0-16\pi\leq C\rho^{-q}$.
In particular, \lemref{euclid} applies to $S$.

We shall need $sD_0^2=o(1)$ as $\rho\to\infty$. Since $q>1/2$,
both $4q$ and $4(1+q)/3$ are greater than $2$.
By \eqref{we},
\[
 \begin{aligned}
 \|h_L\|_4^4&\leq CL^{-2}\int_\Sigma r^{-4q}\,d\mu_{0,x}
                  \leq CL^{-2}\rho^{2-4q},\\
 \|\partial_y h_L\|_{4/3}^{4/3}
 &\leq CL^{-2/3}\int_\Sigma r^{-4(1+q)/3}\,d\mu_{0,x}
                  \leq CL^{-2/3}\rho^{2-4(1+q)/3}.
 \end{aligned}
\]
These yield
\begin{equation}\label{scales}
 D_0^2\leq CL^{-1}\rho^{1-2q},\qquad
 sD_0^2\leq C(s/L)\rho^{1-2q}=o(1) .
\end{equation}
The convergence is uniform in $L$ by \eqref{coarse}.

By \eqref{metricerror} and H\"older's inequality,
\[
 \|\cH(G_L)-H_0\|_{4/3}
 \leq C\big(\|h_L\|_4\|A_0\|_2+\|\partial_y h_L\|_{4/3}\big)\leq C'D_0 .
\]
Since $|S|_0=4\pi$, we have
\[
 \|H_0-2\|_{4/3}
 \leq \|H_0-\cH(G_L)\|_{4/3}+\|\cH(G_L)-2\|_{4/3}
 \leq CD_0+(4\pi)^{1/4}\|\cH(G_L)-2\|_2 .
\]
It follows from \eqref{two} that
\begin{equation}\label{ap}
 \|H_0-2\|_{4/3}+\|\A_0\|_{4/3}
 \leq C\big(\|\cH(G_L)-2\|_2+D_0\big).
\end{equation}

\medskip

\subsection{An expansion of the Willmore functional}

For any $\Sigma$ as in Section~\ref{localarea}, let $S=L^{-1}\Sigma$.
Expanding $\|\cH(G_L)-2\|_2^2$ and using $|S|_0=4\pi$, we obtain
\begin{equation}\label{massidentity}
 \mathcal W_g=16\pi+\|\cH(G_L)-2\|_2^2
       +4(M_0-8\pi)+4\int_S(\cH(G_L)-H_0)\,d\mu_0 .
\end{equation}
For $a$ sufficiently small, \thmref{totalmean} gives a lower bound
for $M_0-8\pi$. To compute the last integral in \eqref{massidentity},
we keep $S$ fixed and vary the ambient metric. Integrating the
first variation of $\cH$ over $S$ gives a flux integral and a
term involving $\A_0$, which we estimate by \eqref{ap}. For a
related computation along the inverse mean curvature flow, see
Huisken and Ilmanen \cite[Lemma~7.4, (7.11) and (7.15)]{HI}.

For a symmetric two-tensor $k'$ in the ambient space, write
$\partial_V k'=\nabla^\delta_V k'$. In Cartesian coordinates,
define the vector field $J(k')$ by
\begin{equation}\label{admfield}
 J(k')_i=\partial_j k'_{ij}-\partial_i\tr_\delta k' .
\end{equation}
Here and below we sum over repeated Cartesian indices from $1$ to $3$.
We write $J_x$ or $J_y$ to indicate the coordinates in which the
derivatives are taken.

Let $Q_t=\delta+tk'$. For a quantity $B$ depending on the metric,
write $\dot B=DB_\delta[k']=\left.\frac{d}{dt}\right|_{t=0}B(Q_t)$.
In particular, the linearization of the scalar curvature at
$\delta$ is $DR_\delta[k']=\diver_\delta J(k')$.

We first compute the variation of the second fundamental form.
Fix a local Euclidean orthonormal frame $e_1,e_2$ on $S$,
independent of $t$. Recall that $N=\nu_\delta$. Differentiating the identity $Q_t(\nu_{Q_t},\nu_{Q_t})=1$ at $t=0$, we obtain
\[
    k'(N,N)+2\langle\dot{\nu},N\rangle=0.
\]Hence
\begin{equation}\label{normalvariation}
 \left.\frac{d}{dt}\right|_{t=0}Q_t(N,\nu_{Q_t})
 =k'(N,N)+\langle\dot\nu,N\rangle=\tfrac12 k'(N,N).
\end{equation}
We also have
\[\left.\frac{d}{dt}\right|_{t=0}Q_t(\Gamma_{Q_t}(e_i,e_j),\nu_{Q_t})=\langle\dot\Gamma(e_i,e_j),N\rangle.\] Thus, by \eqref{normalvariation}
and the formula for $A_Q$ in Section~\ref{localarea},
\begin{subequations}
\begin{equation}\label{avariation}
 \dot A_{ij}=\tfrac12 k'(N,N)(A_0)_{ij}
              -\langle\dot\Gamma(e_i,e_j),N\rangle .
\end{equation}
Differentiating $ Q_t^{-1} Q_t=\Id$ at $t=0$, we obtain
\[
 \left.\frac{d}{dt}\right|_{t=0}\bar Q_t^{ij}=-k'(e_i,e_j).
\]
Thus, by \eqref{metricmean} and \eqref{avariation}, we have
\begin{equation}\label{hvariation}
 DH_\delta[k']=-\langle(k')^T,A_0\rangle+\tfrac12 H_0 k'(N,N)
    -\sum_{i=1}^2\langle\dot\Gamma(e_i,e_i),N\rangle ,
\end{equation}
\end{subequations}
where $(k')^T=k'|_{TS}$ and the inner product of two tensors on $S$
is taken with respect to the induced Euclidean metric.

Since $\nabla^\delta Q_t=t\nabla^\delta k'$, the Koszul formula
gives, for any vector fields $X,Y,Z$,
\[
 2Q_t(\Gamma_{Q_t}(X,Y),Z)
 =t\big((\partial_X k')(Y,Z)+(\partial_Y k')(X,Z)
                  -(\partial_Z k')(X,Y)\big).
\]
Take $X=Y=e_i$ and $Z=N$ in the above identity.
Since $\Gamma_\delta=0$, differentiating at $t=0$ gives
\begin{equation}\label{connectionvariation}
 2\langle\dot\Gamma(e_i,e_i),N\rangle
 =2(\partial_{e_i}k')(e_i,N)-(\partial_N k')(e_i,e_i).
\end{equation}

Since $(\bar Q_t)_{ij}=\delta_{ij}+tk'(e_i,e_j)$, we have
\begin{equation}\label{densityvariation}
 \det\bar Q_t=1+t\tr_T k'+O(t^2),\qquad
 \left.\frac{d}{dt}\right|_{t=0}(\det\bar Q_t)^{1/4}
 =\frac14\tr_T k',
\end{equation}
where $\tr_T k'=\sum_{i=1}^2 k'(e_i,e_i)$.
Differentiating $\cH(Q_t)=(\det\bar Q_t)^{1/4}H_{Q_t}$
at $t=0$ and using \eqref{densityvariation}, we obtain
\begin{equation}\label{weightedvariation}
 D\cH_\delta[k']=DH_\delta[k']+\tfrac14 H_0\tr_T k'.
\end{equation}

To compute $\sum_i\langle\dot\Gamma(e_i,e_i),N\rangle$ in
\eqref{hvariation}, let $\alpha$ be the one-form on $S$ given by
$\alpha(V)=k'(N,V)$. Denote by $\nabla^S$ the Levi-Civita
connection of the induced Euclidean metric on $S$. Recall that
\[
 \nabla^\delta_{e_i}N=\sum_j(A_0)_{ij}e_j,\qquad
 \nabla^\delta_{e_i}e_i=\nabla^S_{e_i}e_i-(A_0)_{ii}N.
\]
By the definition of the divergence, we obtain
\begin{equation}\label{tangentdiv}
 \begin{aligned}
 \diver_S\alpha
 &=\sum_i\big(e_i(k'(N,e_i))-k'(N,\nabla^S_{e_i}e_i)\big)\\
 &=\sum_i\big((\partial_{e_i}k')(N,e_i)+k'(\nabla^\delta_{e_i}N,e_i)
       +k'(N,\nabla^\delta_{e_i}e_i-\nabla^S_{e_i}e_i)\big)\\
 &=\sum_i(\partial_{e_i}k')(e_i,N)
   +\langle(k')^T,A_0\rangle-H_0 k'(N,N).
 \end{aligned}
\end{equation}
On the other hand, by \eqref{admfield}, we have
\begin{equation}\label{normalflux}
 \begin{aligned}
 \langle J(k'),N\rangle
 &=(\diver_\delta k')(N)-\partial_N\tr_\delta k'\\
 &=\sum_i(\partial_{e_i}k')(e_i,N)
   -\sum_i(\partial_N k')(e_i,e_i).
 \end{aligned}
\end{equation}
Adding \eqref{tangentdiv} and \eqref{normalflux} and using
\eqref{connectionvariation}, we obtain
\begin{equation}\label{connectiontrace}
 2\sum_i\langle\dot\Gamma(e_i,e_i),N\rangle
 =\diver_S\alpha+\langle J(k'),N\rangle
 -\langle(k')^T,A_0\rangle+H_0 k'(N,N).
\end{equation}
Substituting \eqref{connectiontrace} into \eqref{hvariation},
we obtain
\[
 2DH_\delta[k']
 =-\langle J(k'),N\rangle-\diver_S\alpha
  -\langle(k')^T,A_0\rangle.
\]
Substituting the above identity into \eqref{weightedvariation}
and using
\[
 -\tfrac12\langle(k')^T,A_0\rangle
 +\tfrac14 H_0\tr_T k'
 =-\tfrac12\langle(k')^T,\A_0\rangle,
\]
we obtain
\begin{equation}\label{lin}
 D\cH_\delta[k']
 =-\tfrac12\langle J(k'),N\rangle
  -\tfrac12\diver_S\alpha
  -\tfrac12\langle(k')^T,\A_0\rangle.
\end{equation}

We next take $k'=h_L$ and put
$E_L=\cH(G_L)-H_0-D\cH_\delta[h_L]$.
To estimate $E_L$, we use \eqref{metricform} along
$Q_t=\delta+t h_L$. Since $\partial_y Q_t=t\partial_y h_L$,
we have
\[
 \cH(Q_t)=\mathsf B_1(Q_t)A_0+t\mathsf B_2(Q_t)\partial_y h_L .
\]
Differentiating at $t=0$ gives
\[
 D\cH_\delta[h_L]=D\mathsf B_1(\delta)[h_L]A_0
                       +\mathsf B_2(\delta)\partial_y h_L .
\]
It follows that
\[
 \begin{aligned}
 E_L={}&\big(\mathsf B_1(G_L)-\mathsf B_1(\delta)
                   -D\mathsf B_1(\delta)[h_L]\big)A_0+\big(\mathsf B_2(G_L)-\mathsf B_2(\delta)\big)\partial_y h_L .
 \end{aligned}
\]
Since $\|h_L\|_\infty\leq C\rho^{-q}$ by \eqref{afhyp}, the bounds
on the derivatives of $\mathsf B_i$ in Section~\ref{localarea}
hold along the whole segment $0\leq t\leq1$.
Applying Taylor's formula to $\mathsf B_1$ and the mean value
theorem to $\mathsf B_2$, we obtain
\begin{subequations}
\begin{equation}\label{herror}
 |E_L|\leq C\big(|h_L|^2|A_0|+|h_L||\partial_y h_L|\big).
\end{equation}
In particular, $\|\partial_y h_L\|_\infty$ need not be small.
Applying H\"older's inequality to \eqref{herror}, we have
\begin{equation}\label{intremainder}
 \|E_L\|_1\leq C\big(\|h_L\|_4^2\|A_0\|_2
              +\|h_L\|_4\|\partial_y h_L\|_{4/3}\big).
\end{equation}
Integrating \eqref{lin} with $k'=h_L$ and using the definition
of $E_L$, we conclude
\begin{equation}\label{integratedflux}
 \begin{aligned}
 4\int_S(\cH(G_L)-H_0)\,d\mu_0
 =-2\int_S J_y(h_L)\cdot N\,d\mu_0-2\int_S\langle h_L^T,\A_0\rangle\,d\mu_0
        +4\int_S E_L\,d\mu_0 .
 \end{aligned}
\end{equation}
\end{subequations}

\medskip

\subsection{An upper bound for the Hawking mass}
Suppose now that $\mathcal W_g\leq16\pi$. Recall from
Section~\ref{localarea} that
\[
 \|A_0\|_2\leq C,\qquad a^2\leq C\rho^{-q}.
\]
We first estimate the terms on the right-hand side of
\eqref{integratedflux}. By \eqref{intremainder} and the
definition of $D_0$, we have
\[
 \|E_L\|_1\leq CD_0^2.
\]
Moreover, by H\"older's inequality and \eqref{ap}, we obtain
\begin{equation}\label{mixedflux}
 \begin{aligned}
 \left|\int_S\langle h_L^T,\A_0\rangle\,d\mu_0\right|
 &\leq\|h_L\|_4\|\A_0\|_{4/3}\\
 &\leq CD_0\big(\|\cH(G_L)-2\|_2+D_0\big).
 \end{aligned}
\end{equation}

Set $k=g-\delta$ in the $x$ coordinates. Since $h_L(y)=k(Ly)$,
it follows from \eqref{admfield} that $J_y(h_L)(y)=LJ_x(k)(Ly)$.
Changing variables and using $\iota_L^*d\mu_{0,x}=L^2d\mu_0$,
we obtain
\begin{equation}\label{fluxscale}
 \int_S\langle J_y(h_L),N\rangle\,d\mu_0
 =\frac1L\int_\Sigma\langle J_x(k),N\rangle\,d\mu_{0,x}.
\end{equation}
Substituting \eqref{fluxscale} into \eqref{integratedflux} and
using \eqref{mixedflux} and $\|E_L\|_1\leq CD_0^2$, we obtain
\begin{equation}\label{meanflux}
 \begin{aligned}
 &\left|4\int_S(\cH(G_L)-H_0)\,d\mu_0
       +\frac2L\int_\Sigma\langle J_x(k),N\rangle\,d\mu_{0,x}\right|\\
 &\quad\leq 2\left|\int_S\langle h_L^T,\A_0\rangle\,d\mu_0\right|
                +4\|E_L\|_1\\
 &\quad\leq CD_0\|\cH(G_L)-2\|_2+CD_0^2\\
 &\quad\leq\tfrac14\|\cH(G_L)-2\|_2^2+C'D_0^2.
 \end{aligned}
\end{equation}

It remains to estimate $4(M_0-8\pi)$ in \eqref{massidentity}.
Since $a^2\leq C\rho^{-q}$, we may apply \thmref{totalmean}
for $\rho$ sufficiently large. By \eqref{keep} and \eqref{ap},
we obtain
\[
 \begin{aligned}
 4(M_0-8\pi)
 &\geq -Ca\|H_0-2\|_{4/3}^2\\
 &\geq -C_1a\big(\|\cH(G_L)-2\|_2^2+D_0^2\big)\\
 &\geq -\tfrac14\|\cH(G_L)-2\|_2^2-CD_0^2,
 \end{aligned}
\]
where we have taken $\rho$ sufficiently large so that
$C_1a\leq1/4$.
Substituting this estimate and \eqref{meanflux}
into \eqref{massidentity}, we obtain
\begin{equation}\label{willmoreflux}
 16\pi-\mathcal W_g\leq
 \frac2L\int_\Sigma J_x(k)\cdot N\,d\mu_{0,x}
 -\tfrac12\|\cH(G_L)-2\|_2^2+CD_0^2 .
\end{equation}
Multiplying both sides of \eqref{willmoreflux} by $s/(32\pi)$,
omitting the nonpositive term and using \eqref{scales}, we obtain
\begin{equation}\label{flux}
 \mk(\Sigma)\leq\frac{s}{L}\left(\frac1{16\pi}
            \int_\Sigma J_x(k)\cdot N\,d\mu_{0,x}
               +C\rho^{1-2q}\right).
\end{equation}

For a coordinate sphere $C_t=\{|x|=t\}$ in the end, write
\begin{equation}\label{sphereflux}
 \mathcal F(t)=\int_{C_t}J_x(k)\cdot N\,d\mu_{0,x}.
\end{equation}
If $m=\adm$ is finite, then $\mathcal F(t)\to16\pi m$ as $t\to\infty$.
We now apply the divergence theorem to estimate the integral in
\eqref{flux}.

\begin{prop}\label{afasy}
Assume \eqref{afhyp} and $0<m=\adm<\infty$. Let $\Sigma$ be a
smooth embedded two-sphere in the end and set $\rho=\rho(\Sigma)$.
If $\Sigma$ does not enclose the core, then
\begin{equation}\label{afsmall}
                   \mk(\Sigma)\leq o(1).
\end{equation}
If $\Sigma$ encloses the core, then
\begin{equation}\label{affluxupper}
                   \mk(\Sigma)\leq m+o(1).
\end{equation}
In both cases, the error term $o(1)$ depends only on $\rho$
and tends to zero as $\rho\to\infty$.
\end{prop}

\begin{proof}
If $\mathcal W_g(\Sigma)>16\pi$, then $\mk(\Sigma)<0$ and both
estimates are immediate. We may therefore assume that
$\mathcal W_g(\Sigma)\leq16\pi$, so that \eqref{flux} holds.

\hypersetup{bookmarksdepth=3}
\newcommand{\massstep}[2]{%
  \par
  \noindent\pdfbookmark[3]{Step #1. #2}{mass.step.#1}%
  {\bf Step~#1. #2.}}
\massstep{1}{The expansion of the scalar curvature}
Since $g=\delta+k$ in the $x$ coordinates,
\[
 \Gamma^\ell_{ij}=\tfrac12 g^{\ell m}
 \big(\partial_i k_{jm}+\partial_j k_{im}-\partial_m k_{ij}\big).
\]
Contracting the indices $j$ and $\ell$, we obtain
$\Gamma^\ell_{i\ell}=\tfrac12g^{\ell m}\partial_i k_{\ell m}$.
 We also have
\[
 \begin{aligned}
 g^{ij}\partial_\ell\Gamma^\ell_{ij}
 &=g^{ij}g^{\ell m}\big(\partial_i\partial_\ell k_{jm}
                      -\tfrac12\partial_\ell\partial_m k_{ij}\big)
                      +O(|\partial k|^2),\\
 g^{ij}\partial_j\Gamma^\ell_{i\ell}
 &=\tfrac12 g^{ij}g^{\ell m}\partial_i\partial_j k_{\ell m}
                      +O(|\partial k|^2).
 \end{aligned}
\]
Interchanging $(i,j)$ and $(\ell,m)$ in the term containing
$\partial_\ell\partial_m k_{ij}$ and using
$\Gamma^\ell_{ij}=O(|\partial k|)$, we obtain
\begin{equation}\label{scalarexpansion}
 \begin{aligned}
 R_g&=g^{ij}\big(\partial_\ell\Gamma^\ell_{ij}
                  -\partial_j\Gamma^\ell_{i\ell}\big)+O(|\partial k|^2)\\
    &=g^{ij}g^{\ell m}\big(\partial_i\partial_\ell k_{jm}
                  -\partial_i\partial_j k_{\ell m}\big)+O(|\partial k|^2).
 \end{aligned}
\end{equation}
On the other hand, by \eqref{admfield},
\[
 \delta^{ij}\delta^{\ell m}\big(\partial_i\partial_\ell k_{jm}
                  -\partial_i\partial_j k_{\ell m}\big)
 =\partial_i\big(\partial_j k_{ij}-\partial_i k_{jj}\big)
 =\diver_\delta J_x(k).
\]
Since $g^{ij}g^{\ell m}-\delta^{ij}\delta^{\ell m}=O(|k|)$,
it follows from \eqref{afhyp} and \eqref{scalarexpansion} that
\begin{equation}\label{scalarerror}
 |R_g-\diver_\delta J_x(k)|\leq
 C\big(|k||\partial^2 k|+|\partial k|^2\big)\leq C'r^{-2-2q}.
\end{equation}
Choose $r_0$ sufficiently large so that 
\eqref{scalarerror} holds for $r\geq r_0$. Since $2q>1$, for
$\rho\geq r_0$ we have
\begin{equation}\label{fluxerror}
 \int_{\{r\geq\rho\}}|R_g-\diver_\delta J_x(k)|\,dx
 \leq C\int_\rho^\infty r^{-2q}\,dr\leq C'\rho^{1-2q},
\end{equation}
where $dx$ denotes the Euclidean volume element.

\massstep{2}{Integrability of the scalar curvature}
Applying the divergence theorem to $\{r_0<r<T\}$ and using
\eqref{sphereflux} and \eqref{fluxerror} with $\rho=r_0$, we have
\[
 0\leq\int_{\{r_0<r<T\}}R_g\,dx
 =\mathcal F(T)-\mathcal F(r_0)+O(r_0^{1-2q}).
\]
Since $\mathcal F(T)\to16\pi m$ and  $R_g\geq0$,
there holds $\int_{\{r\geq r_0\}}R_g\,dx<\infty$.
In particular,
\begin{equation}\label{scalartail}
 \int_{\{r\geq\rho\}} R_g\,dx\longrightarrow0
 \qquad\text{as }\rho\to\infty .
\end{equation}

\massstep{3}{The flux through the surface}
Let $\Omega$ be the component of $\R^3\setminus\Sigma$ which does
not contain the origin. Since $B_\rho(0)$ is connected and disjoint
from $\Sigma$, we have $\Omega\subset\{r\geq\rho\}$.

If $\Sigma$ does not enclose the core, then $\Omega$ is bounded
and its outward unit normal is $N$. By the divergence theorem and
\eqref{fluxerror},
\begin{equation}\label{boundedflux}
 \int_\Sigma J_x(k)\cdot N\,d\mu_{0,x}
 =\int_\Omega R_g\,dx+O(\rho^{1-2q})=o(1),
\end{equation}
where we have used $0\leq\int_\Omega R_g\,dx
\leq\int_{\{r\geq\rho\}}R_g\,dx$ and \eqref{scalartail}.

If $\Sigma$ encloses the core, then $\Omega$ is unbounded and its
outward unit normal along $\Sigma$ is $-N$. For $T>\max_\Sigma r$,
the divergence theorem on $\Omega\cap B_T(0)$ gives
\[
 \mathcal F(T)-\int_\Sigma J_x(k)\cdot N\,d\mu_{0,x}
 =\int_{\Omega\cap B_T(0)}\diver_\delta J_x(k)\,dx .
\]
By \eqref{fluxerror}, the integral of $\diver_\delta J_x(k)-R_g$
over $\Omega$ converges absolutely and is $O(\rho^{1-2q})$.
Since $R_g$ is integrable on $\Omega$ by Step~2, we may let
$T\to\infty$ to obtain
\begin{equation}\label{exteriorflux}
 \int_\Sigma J_x(k)\cdot N\,d\mu_{0,x}
 =16\pi m-\int_\Omega R_g\,dx+O(\rho^{1-2q})
 \leq16\pi m+C\rho^{1-2q}.
\end{equation}
Substituting \eqref{boundedflux} and \eqref{exteriorflux} into
\eqref{flux} and using $s/L=1+O(\rho^{-q})$ by \eqref{coarse},
we obtain
\[
 \mk(\Sigma)\leq
 \begin{cases}
 C\left(\displaystyle\int_{\{r\geq\rho\}} R_g\,dx+\rho^{1-2q}\right)
      &\text{if $\Sigma$ does not enclose the core},\\[4pt]
 m+C\big(m\rho^{-q}+\rho^{1-2q}\big)
      &\text{if $\Sigma$ encloses the core}.
 \end{cases}
\]
The right-hand sides depend on $\Sigma$ only through $\rho$.
Hence \eqref{afsmall} and \eqref{affluxupper} follow from
\eqref{scalartail} and $2q>1$.
\end{proof}
\medskip

\section{A mass estimate in terms of capacity}\label{afcap}

Let $h$ be a smooth Riemannian metric on $\R^3$ and let $D$ be
a bounded domain with smooth connected boundary $S$. Denote by
$E=\R^3\setminus\overline D$ the exterior of $S$ and by $dV_h$
the volume element of $h$. For $1\leq p<3$, we define the
$p$-capacity of $S$ by
\begin{equation}\label{capacity}
 C_p^h(S)=\inf_\psi\int_E|\nabla^h\psi|^p\,dV_h,
\end{equation}
where the infimum is taken over all compactly supported Lipschitz
functions $\psi$ on $\overline E$ such that $0\leq\psi\leq1$ and
$\psi|_S=1$. By a standard approximation argument, the infimum
is unchanged if we restrict ourselves to smooth functions which
are identically one near $S$.

In Section~\ref{afdeform} the smooth surfaces approximating the
boundary of a minimizing hull need not be outward-minimizing.
We shall use the following estimate, in which $C_1^h(S)$ replaces
$|S|_h$ in the Hawking mass.

\begin{lem}\label{aflate}
Suppose that $h$ satisfies \eqref{afhyp} near infinity and
$R_h\geq0$ on $\overline E$. If the ADM mass $m_h$ of $(\R^3,h)$
is finite and positive, then
\begin{equation}\label{capmass}
 \sqrt{\frac{C_1^h(S)}{16\pi}}
 \left(1-\frac{\mathcal W_h(S)}{16\pi}\right)\leq m_h.
\end{equation}
\end{lem}

\begin{proof}
If $H_2(\overline E,S;\mathbb Z)=0$, inequality \eqref{capmass}
follows from Hirsch, Miao and Tam \cite[(5.9) in the proof of
Corollary~5.1]{HMT} and the convergence of $p$-capacities as
$p\downarrow1$ proved by Fogagnolo and Mazzieri
\cite[Theorem~1.2]{FM}.

To prove \eqref{capmass} without this topological assumption,
we follow the method of Agostiniani, Mantegazza, Mazzieri and
Oronzio \cite[Theorem~1.1]{AMMO}. In Step~2 we use the
Jordan--Brouwer separation theorem to show that the regular
level sets are connected.

\noindent{\bf Step~1. The capacitary potential.}
Fix $1<p<2$. We write $C_p(S)=C_p^h(S)$ and suppress $h$ in
$\nabla$, $\diver$, $\Delta$, $dV$ and $d\mu$.
Since $h$ is smooth and satisfies \eqref{afhyp}, it is uniformly
equivalent to $\delta$ on $\R^3$. Thus $(\R^3,h)$ is complete.
By \eqref{afhyp}, its unique end has asymptotic volume ratio one
and $|\Ric_h|=O(r^{-2-q})$. In particular, the Ricci lower bound
in \cite[(1.2)]{BFM} holds after increasing the constant on a
compact set. Thus by \cite[Theorem~2.24]{BFM}, the end is
$p$-nonparabolic and the $p$-Green function tends to zero at infinity.

By \cite[Corollary~2.25]{BFM}, there exists a unique weak
solution $U$ of
\begin{equation}\label{potential}
 \begin{aligned}
 \diver(|\nabla U|^{p-2}\nabla U)&=0 &&\text{in }E,\\
 U&=0 &&\text{on }S,\\
 U&\to1 &&\text{as }r\to\infty.
 \end{aligned}
\end{equation}
Moreover, by \cite[Proposition~2.11]{BFM}, for every regular
value $c\in(0,1)$ of $U$, we have
\begin{equation}\label{pflux}
 C_p(S)=\int_E|\nabla U|^p\,dV
       =\int_{\{U=c\}}|\nabla U|^{p-1}\,d\mu.
\end{equation}

Following \cite[(1.4)--(1.7)]{AMMO}, set
\begin{equation}\label{pradius}
 a=\frac{3-p}{p-1},\qquad
 t_p=a^{-1/a}\left(\frac{C_p(S)}{4\pi}\right)^{1/(3-p)}
\end{equation}
and denote by $S_t$ the level set $\{U=1-(t_p/t)^a\}$ for
$t\geq t_p$. In particular, $S_{t_p}=S$. On each regular level
$S_t$, let $H$ be the mean curvature with respect to
$\nabla U/|\nabla U|$ and set $Z=|\nabla U|/[a(1-U)]$.
Following \cite[(1.10)]{AMMO}, we define
\begin{equation}\label{pfunctional}
 F_p(t)=t\left(4\pi-\frac14\int_{S_t}H^2\,d\mu
       +\int_{S_t}\left(Z-\frac H2\right)^2\,d\mu\right).
\end{equation}

By the strong maximum principle, $0<U<1$ in $E$. By boundary
regularity and the Hopf lemma, $|\nabla U|>0$ in a collar of $S$.
Since $U\to1$ at infinity, $U$ is bounded away from zero outside
this collar. Thus $S_t$ is regular for $t$ close to $t_p$ and
converges smoothly to $S$ as $t\downarrow t_p$. In particular,
\begin{equation}\label{pleft}
 \lim_{t\downarrow t_p}F_p(t)=F_p(t_p).
\end{equation}

By \eqref{afhyp}, the rescaled metrics converge to $\delta$ in
$C^{1,\alpha}$ on fixed annuli for $0<\alpha<1$. Since
$t_p^{3-p}=a^{1-p}C_p(S)/(4\pi)$ is the normalized capacity in
\cite{BFM}, it follows from \cite[Theorem~3.1]{BFM} with $k=1$ that
\begin{equation}\label{pasymptotic}
 U=1-(t_p/r)^a+o_2(r^{-a}).
\end{equation}
In particular, $\partial_rU>0$ outside a large ball. Since $U<1$
on compact subsets of $\overline E$, each ray from the origin
meets $S_t$ exactly once for large $t$. By \eqref{pasymptotic},
$(1-U(ty))/(t_p/t)^a$ converges to $|y|^{-a}$ in $C^2$ on
$\{1/2\leq |y|\leq2\}$. Thus its level set $t^{-1}S_t$ at height
one converges to $\Sph$ in $C^2$ by the implicit function theorem.
It follows that $t^{-2}|S_t|_h\to4\pi$ and $tH\to2$ uniformly
on $S_t$. Moreover, $Z=r^{-1}(1+o(1))$ by \eqref{pasymptotic},
so that $tZ\to1$ uniformly on $S_t$. Thus \eqref{pfunctional} gives
\begin{equation}\label{pright}
 \lim_{t\to\infty}\frac{s_h(S_t)}t=1,\qquad
 \lim_{t\to\infty}\frac{F_p(t)}t=0.
\end{equation}

\noindent{\bf Step~2. Monotonicity on the regular levels.}
We claim that if $t_p\leq t_1<t_2$ and both $S_{t_1}$ and
$S_{t_2}$ are regular, then
\begin{equation}\label{pmonotone}
 F_p(t_1)\leq F_p(t_2).
\end{equation}
Since $U$ may have critical points between the two levels, we
shall first regularize \eqref{potential}.

\smallskip
\noindent\emph{Connectedness of the regular levels.}
Let $0<c<1$. Since $S$ is connected, $\{U<c\}$ contains a connected
collar of $S$. Also, $\{U>c\}$ contains the exterior of a large
ball. Any other component of either set would be relatively compact
in $E$ with boundary value $c$, contrary to the maximum principle.
Thus both sets are connected.

Let $c$ be a regular value and $\Gamma$ a component of $\{U=c\}$.
By the Jordan--Brouwer separation theorem, $\Gamma$ separates
$\R^3$ into two components. Since $U-c$ changes sign across
$\Gamma$, the connected sets $\{U<c\}$ and $\{U>c\}$ lie in
different components. If $x\in\{U=c\}\setminus\Gamma$, then
$\nabla U(x)\ne0$. Hence a sufficiently small ball about $x$
would be disjoint from $\Gamma$ and meet both sets, a contradiction.

\smallskip
\noindent\emph{Approximation of the two regular levels.}
Suppose first that $t_1>t_p$ and set $c_i=1-(t_p/t_i)^a$ for
$i=1,2$. By Step~1, we may choose regular values $c_-,c_+,T$ with
$0<c_-<c_1<c_2<c_+<T<1$. On $\Omega_T=\{0<U<T\}$, consider
the regularized problem \cite[(1.13)]{AMMO}
\begin{equation}\label{regularized}
 \begin{aligned}
 \diver\big((|\nabla U_\epsilon|^2+\epsilon^2)^{(p-2)/2}
                   \nabla U_\epsilon\big)&=0 &&\text{in }\Omega_T,\\
 U_\epsilon&=0 &&\text{on }S,\\
 U_\epsilon&=T &&\text{on }\{U=T\}.
 \end{aligned}
\end{equation}
Since both boundary components of $\Omega_T$ are connected,
the same argument applied to $U_\epsilon$ shows that its regular
level sets are connected.

We keep $c_1,c_2$ fixed as $\epsilon\to0$. By \cite[Section~1.4]{AMMO},
$U_\epsilon$ is smooth in $\Omega_T$ and converges to $U$ in
$C^1_{\rm loc}(\Omega_T)$ and smoothly on compact subsets of
$\Omega_T\cap\{|\nabla U|>0\}$. Thus, for small $\epsilon$,
$U_\epsilon<c_1$ on $\{U=c_-\}$ and $U_\epsilon>c_2$ on $\{U=c_+\}$.
Applying the maximum principle on $\{0<U<c_-\}$ and $\{c_+<U<T\}$,
we obtain
\begin{equation}\label{pcompact}
 \{c_1\leq U_\epsilon\leq c_2\}
 \subset K:=\{c_-\leq U\leq c_+\}\Subset\Omega_T.
\end{equation}

For $i=1,2$, the flow of $\nabla U/|\nabla U|^2$ from $S_{t_i}$
gives coordinates $(x,s)$ in which $U(x,s)=c_i+s$ for $|s|<s_0$.
Choose $s_0$ so small that $|\nabla U|>0$ on $|s|\leq s_0$.
On the complement of this neighborhood in $K$, $|U-c_i|$ has
a positive lower bound. Hence by \eqref{pcompact} and uniform
convergence on $K$, the entire level $S_{i,\epsilon}:=\{U_\epsilon=c_i\}$
lies in $|s|<s_0$. For small $\epsilon$, $\partial_sU_\epsilon>1/2$
and $U_\epsilon-c_i$ has opposite signs at $s=\pm s_0$. Thus
each flow line meets $S_{i,\epsilon}$ exactly once. By the implicit
function theorem, $c_i$ is a regular value of $U_\epsilon$ and
$S_{i,\epsilon}$ converges smoothly to $S_{t_i}$ as a graph.

Write $u=U_\epsilon$ and $z=|\nabla u|$. By the divergence theorem
and \eqref{regularized}, the integral
\begin{equation}\label{regflux}
 Q_\epsilon=\int_{\{u=c\}}(z^2+\epsilon^2)^{(p-2)/2}z\,d\mu
\end{equation}
is independent of the regular value $c\in(0,T)$. Taking $c=c_1$
and using the smooth convergence just proved, we obtain
$Q_\epsilon\to C_p(S)$ by \eqref{pflux}.

Following the notation after \cite[(1.15)]{AMMO}, set
\begin{equation}\label{regtime}
 t_\epsilon(c)=a^{-1/a}
 \left(\frac{Q_\epsilon}{4\pi}\right)^{1/(3-p)}(1-c)^{-1/a},
 \qquad 0\leq c\leq T.
\end{equation}
In particular, by \eqref{pradius},
\begin{equation}\label{timelimit}
 \frac{t_\epsilon(c_i)}{t_i}
 =\left(\frac{Q_\epsilon}{C_p(S)}\right)^{1/(3-p)}
 \longrightarrow1,\qquad i=1,2.
\end{equation}
On $\{z>0\}$, set $\nu=\nabla u/z$ and $H_\epsilon=\diver\nu$.
For each regular level $\{u=c\}$, the analogue of
\eqref{pfunctional} is given by
\begin{equation}\label{regfunctional}
 \frac{F_p^\epsilon(t_\epsilon(c))}{t_\epsilon(c)}
 =4\pi+\int_{\{u=c\}}
 \left(\frac{z^2}{a^2(1-c)^2}-\frac{zH_\epsilon}{a(1-c)}\right)d\mu.
\end{equation}
Since $U_\epsilon\to U$ smoothly near $S_{t_i}$ and
$S_{i,\epsilon}\to S_{t_i}$ smoothly, taking $c=c_i$ and
using \eqref{timelimit} gives
\begin{equation}\label{reglimit}
 F_p^\epsilon(t_\epsilon(c_i))\longrightarrow F_p(t_i),
 \qquad i=1,2.
\end{equation}

\smallskip
\noindent\emph{Passage through critical levels.}
Fix $\epsilon>0$ sufficiently small and set
\[
 D_\epsilon=\{c_1<u<c_2\},\qquad
 D_\epsilon^*=D_\epsilon\cap\{z>0\},\qquad d=a(1-u).
\]
On $D_\epsilon^*$, write $\nabla^\top z=\nabla z-\nu(z)\nu$.
Following \cite[(1.14)]{AMMO}, set $X_\epsilon=V_\epsilon+Y_\epsilon$,
where
\begin{subequations}
\begin{equation}\label{regfield}
 \begin{aligned}
 V_\epsilon&=\frac{4\pi}{Q_\epsilon}t_\epsilon(u)
             (z^2+\epsilon^2)^{(p-2)/2}\nabla u,\\
 Y_\epsilon&=\frac{t_\epsilon(u)}d
       \left(\nabla^\top z+z\left(\frac zd-H_\epsilon\right)\nu\right).
 \end{aligned}
\end{equation}
By \eqref{regflux}, the flux of $V_\epsilon$ across $S_{i,\epsilon}$
in the direction of $\nu$ is $4\pi t_\epsilon(c_i)$. Adding the
flux of $Y_\epsilon$ and using \eqref{regfunctional}, we obtain
\begin{equation}\label{endpointflux}
 \int_{S_{i,\epsilon}}\langle X_\epsilon,\nu\rangle\,d\mu
 =F_p^\epsilon(t_\epsilon(c_i)),\qquad i=1,2.
\end{equation}
Since $z^2=|\nabla u|^2$ is smooth, $V_\epsilon$ is smooth even
at the critical points of $u$. By \eqref{regularized},
\begin{equation}\label{smoothdiv}
 \diver V_\epsilon=\frac{4\pi}{Q_\epsilon}t_\epsilon'(u)
           (z^2+\epsilon^2)^{(p-2)/2}z^2\geq0.
\end{equation}
\end{subequations}
Since $\nu$ is undefined where $z=0$, we cut off $Y_\epsilon$
near the critical points of $u$. To estimate the resulting error,
we expand \eqref{regularized} and use $\Delta u=\nu(z)+zH_\epsilon$
to obtain
\begin{equation}\label{normalz}
 \Delta u=\frac{(2-p)z^2}{z^2+\epsilon^2}\nu(z),\qquad
 \nu(z)=-\beta zH_\epsilon,\qquad
 \beta=\frac{z^2+\epsilon^2}{(p-1)z^2+\epsilon^2}.
\end{equation}
Since $1\leq\beta\leq1/(p-1)$ and $d\geq a(1-c_2)>0$,
it follows from \eqref{regfield} and \eqref{normalz} that
\begin{equation}\label{cutoffsign}
 \begin{aligned}
 \langle Y_\epsilon,\nabla z\rangle
 &=\frac{t_\epsilon(u)}d\left(
 |\nabla^\top z|^2+\beta z^2H_\epsilon
                  \left(H_\epsilon-\frac zd\right)\right)\\
 &\geq-\frac{t_\epsilon(u)\beta}{4d^3}z^4\geq-C_\epsilon z^4,
 \end{aligned}
\end{equation}
where we used $H_\epsilon(H_\epsilon-z/d)\geq-z^2/(4d^2)$.

Let $\eta$ be a smooth nondecreasing function on $[0,\infty)$
equal to zero on $[0,1]$ and one on $[2,\infty)$. Set
$X_{\epsilon,k}=V_\epsilon+\eta(kz)Y_\epsilon$, extending the
second term by zero on $\{z=0\}$.
Then $X_{\epsilon,k}$ is smooth on $\overline{D_\epsilon}$
and agrees with $X_\epsilon$ on $\partial D_\epsilon$ for all
large $k$, since $\min_{\partial D_\epsilon}z>0$.
On the support of $\eta'(kz)$, we have $z\leq2/k$. Thus, by
\eqref{cutoffsign}, on $D_\epsilon^*$ we obtain
\begin{subequations}
\begin{equation}\label{cutofferror}
 \begin{aligned}
 \diver X_{\epsilon,k}
 &=\diver V_\epsilon+\eta(kz)\diver Y_\epsilon
         +k\eta'(kz)\langle Y_\epsilon,\nabla z\rangle\\
 &\geq\diver V_\epsilon+\eta(kz)\diver Y_\epsilon-C_\epsilon k^{-3}.
 \end{aligned}
\end{equation}
On $\{z=0\}$, $\diver X_{\epsilon,k}=\diver V_\epsilon=0$ by
\eqref{smoothdiv}. Since the outward unit normal of $D_\epsilon$
is $\nu$ on $S_{2,\epsilon}$ and $-\nu$ on $S_{1,\epsilon}$, the
divergence theorem and \eqref{endpointflux} give
\begin{equation}\label{cutoffflux}
 \begin{aligned}
 \int_{D_\epsilon^*}\diver X_{\epsilon,k}\,dV
 &=\int_{D_\epsilon}\diver X_{\epsilon,k}\,dV\\
 &=F_p^\epsilon(t_\epsilon(c_2))-F_p^\epsilon(t_\epsilon(c_1)).
 \end{aligned}
\end{equation}

We now derive a lower bound for $\diver Y_\epsilon$ in order to
let $k\to\infty$ with $\epsilon$ fixed.
Let $A_\epsilon$ be the second fundamental form of the level sets
of $u$ with respect to $\nu$ and put $Z_\epsilon=z/d$. By Bochner's
formula and $|\nabla^2u|^2-|\nabla z|^2
=|\nabla^\top z|^2+z^2|A_\epsilon|^2$, we have
\[
 \Delta z-\nu(\Delta u)
 =\frac{|\nabla^\top z|^2}{z}
   +z\big(|A_\epsilon|^2+\Ric_h(\nu,\nu)\big).
\]
Since $\Delta u=\nu(z)+zH_\epsilon$ and $t_\epsilon'(u)=t_\epsilon(u)/d$,
we have
\[
 Y_\epsilon=t_\epsilon'(u)
    \big(\nabla z-(\Delta u)\nu+Z_\epsilon\nabla u\big).
\]
By \eqref{normalz}, $\Delta u=(1-\beta)zH_\epsilon$ and
$\nu(Z_\epsilon)=aZ_\epsilon^2-\beta Z_\epsilon H_\epsilon$.
Taking the divergence and using $t_\epsilon''(u)=(1+a)t_\epsilon'(u)/d$,
we obtain
\[
 \begin{aligned}
 \frac{\diver Y_\epsilon}{z\,t_\epsilon'(u)}
 &=|\nabla^\top\log z|^2+|A_\epsilon|^2+\Ric_h(\nu,\nu)\\
 &\quad+\nu(Z_\epsilon)+(Z_\epsilon-H_\epsilon)
              \left(\frac{\Delta u}{z}+(1+a)Z_\epsilon\right)\\
 &=|\nabla^\top\log z|^2+|A_\epsilon|^2+\Ric_h(\nu,\nu)\\
 &\quad+(\beta-1)H_\epsilon^2-(a+2\beta)Z_\epsilon H_\epsilon
                +(1+2a)Z_\epsilon^2.
 \end{aligned}
\]
Since $|A_\epsilon|^2\geq H_\epsilon^2/2$ and $1\leq\beta\leq1/(p-1)$,
completing the square in $H_\epsilon$ gives
$\diver Y_\epsilon\geq-C_\epsilon$. Here we used the boundedness
of $|\Ric_h|$, $z$, $Z_\epsilon$ and $t_\epsilon'(u)$ on
$\overline{D_\epsilon}\subset K$.

It follows from \eqref{smoothdiv} and \eqref{cutofferror} that
$\diver X_{\epsilon,k}$ is bounded from below independently of
$k$. Moreover, $\diver X_{\epsilon,k}\to\diver X_\epsilon$
pointwise on $D_\epsilon^*$. Since $D_\epsilon^*$ has finite
volume, Fatou's lemma and \eqref{cutoffflux} give
\begin{equation}\label{fatouflux}
 \begin{aligned}
 \int_{D_\epsilon^*}\diver X_\epsilon\,dV
 &\leq\liminf_{k\to\infty}
          \int_{D_\epsilon^*}\diver X_{\epsilon,k}\,dV\\
 &=F_p^\epsilon(t_\epsilon(c_2))-F_p^\epsilon(t_\epsilon(c_1)).
 \end{aligned}
\end{equation}
\end{subequations}
In particular, $\diver X_\epsilon$ is integrable on $D_\epsilon^*$
since its negative part is bounded.

\smallskip
\noindent\emph{The error in the monotonicity formula.}
Let $N_\epsilon$ be the set of critical values of $u$. Since $u$
is smooth, $N_\epsilon$ has measure zero by Sard's theorem.
For a regular value $c\in(c_1,c_2)$, denote by $K_c$ the Gauss
curvature of $\Gamma_c=\{u=c\}$. By the coarea formula,
\begin{equation}\label{regcoarea}
 \int_{D_\epsilon^*}\diver X_\epsilon\,dV
 =\int_{(c_1,c_2)\setminus N_\epsilon}
       \left(\int_{\Gamma_c}\frac{\diver X_\epsilon}{z}\,d\mu\right)dc.
\end{equation}

To estimate the inner integral, we use the Gauss equation
\[
 |A_\epsilon|^2+\Ric_h(\nu,\nu)
 =\frac12\big(R_h+|\A_\epsilon|^2\big)-K_c+\frac34H_\epsilon^2.
\]
Substituting this identity into the expression for
$\diver Y_\epsilon$ and using $a=2/(p-1)-1$, we obtain
\[
 \begin{aligned}
 \frac{\diver Y_\epsilon}{z\,t_\epsilon'(c)}
 &=|\nabla^\top\log z|^2+\frac12\big(R_h+|\A_\epsilon|^2\big)-K_c\\
 &\quad+(4\beta-1)(Z_\epsilon-H_\epsilon/2)^2\\
 &\quad+4\left(\frac1{p-1}-\beta\right)
                   Z_\epsilon(Z_\epsilon-H_\epsilon/2).
 \end{aligned}
\]
By \eqref{normalz} and $d\geq a(1-c_2)$, we have
\[
 0\leq\left(\frac1{p-1}-\beta\right)Z_\epsilon
 =\frac{(2-p)\epsilon^2z}{(p-1)((p-1)z^2+\epsilon^2)d}
 \leq C\epsilon.
\]
Since $4\beta-1\geq3$, completing the square shows that the sum
of the last two terms is bounded below by $-C\epsilon^2$.
Moreover, $t_\epsilon'$ is uniformly bounded on $[c_1,c_2]$ by
\eqref{regtime} and $Q_\epsilon\to C_p(S)$. Thus, by $R_h\geq0$
and \eqref{smoothdiv}, we obtain
\begin{equation}\label{regdiv}
 \frac{\diver X_\epsilon}{z}
 \geq t_\epsilon'(c)\left(
 \frac{4\pi}{Q_\epsilon}(z^2+\epsilon^2)^{(p-2)/2}z-K_c\right)
 -C\epsilon^2.
\end{equation}
Here $C$ is independent of $\epsilon$ for fixed $p$, $c_1$ and $c_2$.

Since $\Gamma_c$ is connected, $\chi(\Gamma_c)\leq2$. Hence
by \eqref{regflux} and the Gauss--Bonnet theorem,
\begin{equation}\label{topology}
 \int_{\Gamma_c}\left(
 \frac{4\pi}{Q_\epsilon}(z^2+\epsilon^2)^{(p-2)/2}z-K_c\right)d\mu
 =4\pi-2\pi\chi(\Gamma_c)\geq0.
\end{equation}
Since $t_\epsilon'(c)>0$, it follows from \eqref{fatouflux} and
\eqref{regcoarea}--\eqref{topology} that
\begin{equation}\label{regerror}
 \begin{aligned}
 F_p^\epsilon(t_\epsilon(c_2))-F_p^\epsilon(t_\epsilon(c_1))
 &\geq-C\epsilon^2\int_{(c_1,c_2)\setminus N_\epsilon}
                          |\Gamma_c|_h\,dc\\
 &=-C\epsilon^2\int_{D_\epsilon}|\nabla U_\epsilon|\,dV
 \geq-C'\epsilon^2.
 \end{aligned}
\end{equation}
Here we used the coarea formula, \eqref{pcompact} and the
$C^1$ convergence of $U_\epsilon$ on $K$.
Letting $\epsilon\to0$ in \eqref{regerror} and using
\eqref{reglimit}, we obtain \eqref{pmonotone} for $t_1>t_p$.
The case $t_1=t_p$ follows by letting $t_1\downarrow t_p$
through regular levels and using \eqref{pleft}.

\noindent{\bf Step~3. The estimate at infinity.}
By Step~1, $|\nabla U|>0$ between any two sufficiently large
levels $S_{t_1}$ and $S_{t_2}$. Thus we may take $u=U$,
$\epsilon=0$ and $Q_0=C_p(S)$ in \eqref{regtime} and \eqref{regfield}--\eqref{smoothdiv}.
By the divergence theorem and the coarea formula,
\[
 F_p(t_2)-F_p(t_1)
 =\int_{t_1}^{t_2}\int_{S_t}\frac{\diver X_0}{|\nabla U|}
                       \frac{a(1-c)}{t}\,d\mu\,dt,
 \qquad c=1-(t_p/t)^a.
\]
Here $dc/dt=a(1-c)/t$ cancels the factor $t_0'(c)=t/[a(1-c)]$
in the divergence formula. Since $S_t$ is a two-sphere, the flux
and Gauss curvature terms cancel by \eqref{pflux} and Gauss--Bonnet.
Moreover, $\beta=1/(p-1)$ and $4\beta-1=1+2a$. Differentiating
with respect to $t_2$ and using the divergence identity
in \cite[(1.11)]{AMMO}, we obtain
\begin{equation}\label{pderivative}
 F_p'(t)=\int_{S_t}\left(
 \big|\nabla_{S_t}\log|\nabla U|\big|^2+\frac{R_h+|\A|^2}{2}
 +(1+2a)(Z-H/2)^2\right)d\mu,
\end{equation}
where $\A$ is the trace-free second fundamental form of $S_t$.

Since $R_h\geq0$ and $a>0$, it follows from \eqref{pfunctional}
and \eqref{pderivative} that
\begin{equation}\label{pmass}
 -t^2\left(\frac{F_p(t)}t\right)'
 =F_p(t)-tF_p'(t)
 \leq\frac t4(16\pi-\mathcal W_h(S_t))
 =8\pi\,\frac t{s_h(S_t)}\mk^h(S_t).
\end{equation}
For large $t$, $S_t$ encloses the core and $\rho(S_t)\to\infty$.
Applying \propref{afasy} to $(\R^3,h)$, we obtain
$\limsup_{t\to\infty}\mk^h(S_t)\leq m_h$. Thus by \eqref{pright}
and \eqref{pmass}, for every $\epsilon>0$ and all sufficiently large $t$,
\[
 -\left(\frac{F_p(t)}t\right)'\leq\frac{8\pi(m_h+\epsilon)}{t^2}.
\]
Integrating from $t$ to infinity and using $F_p(t)/t\to0$ and
\eqref{pmonotone}, we obtain $F_p(t_p)\leq F_p(t)\leq8\pi(m_h+\epsilon)$.
Letting $\epsilon\downarrow0$ and omitting the nonnegative square
in \eqref{pfunctional} at $t=t_p$, we obtain
\begin{equation}\label{capboundary}
 4\pi t_p\left(1-\frac{\mathcal W_h(S)}{16\pi}\right)
 \leq F_p(t_p)\leq8\pi m_h.
\end{equation}

\noindent{\bf Step~4. Passage to the limit as $p\downarrow1$.}
We first note that $C_p(S)$ agrees with the $p$-capacity of $D$
in \cite[(4.1)]{FM}. Indeed, the smooth test functions in
\eqref{capacity} which equal one near $S$ extend by one in $D$.
Conversely, truncating the test functions in \cite[(4.1)]{FM} at
one and restricting them to $\overline E$ gives admissible
functions in \eqref{capacity} without increasing their energy.

Since $h$ is uniformly equivalent to $\delta$, the Euclidean
isoperimetric inequality holds on $(\R^3,h)$ up to a constant.
Thus by \cite[Theorem~1.2 and (4.8)]{FM},
\[
 \lim_{p\downarrow1} C_p(S)=C_1(S).
\]
Since $a^{-1/a}\to1$ as $p\downarrow1$, it follows from
\eqref{pradius} that
\[
 \lim_{p\downarrow1}\frac{t_p}{2}
 =\frac12\left(\frac{C_1(S)}{4\pi}\right)^{1/2}
 =\sqrt{\frac{C_1(S)}{16\pi}}.
\]
Dividing \eqref{capboundary} by $8\pi$ and letting $p\downarrow1$,
we obtain \eqref{capmass}.
\end{proof}
\medskip

\section{The minimizing hull and a harmonic conformal change}\label{deformation}

We extend $g$ smoothly across a coordinate ball to a complete metric
on $\R^3$, still denoted by $g$. We only assume that $R_g\geq0$
outside a sufficiently large coordinate ball.

\medskip

\subsection{The minimizing hull and the area loss}\label{afhull}
Let $\Sigma$ be a smooth embedded two-sphere enclosing the core.
Suppose that $\rho=\rho(\Sigma)$ is sufficiently large and
$\mathcal W_g(\Sigma)\leq16\pi$. Denote by $D_\Sigma$ the bounded
domain enclosed by $\Sigma$.

Since $g$ is uniformly equivalent to $\delta$ on $\R^3$, the
Euclidean isoperimetric inequality holds up to a constant. Thus
by Fogagnolo and Mazzieri \cite[Theorem~1.1(i)]{FM}, $D_\Sigma$
admits a bounded strictly outward-minimizing hull $D_\Gamma$.
It minimizes the perimeter among all bounded sets of finite
perimeter containing $D_\Sigma$. By the regularity theorem of
Huisken and Ilmanen \cite[Theorem~1.3(iii)]{HI}, we may take
$D_\Gamma$ to be open with $C^{1,1}$ boundary $\Gamma$.
In particular,
\[
 B_\rho(0)\subset D_\Sigma\subset D_\Gamma.
\]
Both $D_\Gamma$ and its exterior are connected. Otherwise, removing
a component of $D_\Gamma$ disjoint from $D_\Sigma$ or filling a
bounded component of its exterior would decrease the perimeter.
It follows from the Jordan--Brouwer separation theorem that
$\Gamma$ is connected.

The mean curvature of a $C^{1,1}$ boundary is defined almost
everywhere. Thus we may define its Willmore functional and Hawking
mass as in Section~\ref{intro}. We first observe that if $S$ is
the $C^{1,1}$ boundary of a bounded outward-minimizing domain, then
\begin{equation}\label{outwardmean}
 H_S\geq0\quad\text{almost everywhere on }S.
\end{equation}
Indeed, write $S$ locally as a graph $t=\xi(y)$ with the domain
below the graph. For any nonnegative smooth function $\zeta$
compactly supported in the chart, replacing $\xi$ by $\xi+u\zeta$
for small $u>0$ gives a domain containing the original one.
By outward minimality and the first variation of area,
\[
 \int_S H_S\zeta\langle\partial_t,\nu\rangle_g\,d\mu_g\geq0,
\]
where $\nu$ is the outward unit normal of $S$. Since
$\langle\partial_t,\nu\rangle_g>0$, we obtain \eqref{outwardmean}.

Since $D_\Sigma$ is an admissible competitor, the minimizing
property of $D_\Gamma$, \eqref{outwardmean} and the contact
identities in \cite[(1.15)]{HI} give
\begin{equation}\label{afcontact}
 |\Gamma|_g\leq|\Sigma|_g,\quad H_\Gamma=0\ \text{on }\Gamma\setminus\Sigma,
 \quad H_\Gamma=H_\Sigma\geq0\ \text{a.e. on }\Gamma\cap\Sigma.
\end{equation}
Consequently,
\begin{equation}\label{hullwillmore}
 \mathcal W_g(\Gamma)
 =\int_{\Gamma\cap\Sigma}H_\Sigma^2\,d\mu_g\leq\mathcal W_g(\Sigma).
\end{equation}

Set $s=s_g(\Sigma)$, $b=s_g(\Gamma)$ and $F_\Gamma=\Gamma\setminus\Sigma$.
We next estimate the loss of area in passing from $\Sigma$ to $\Gamma$.

\begin{lem}\label{afarea}
For $\rho$ sufficiently large, we have
\begin{equation}\label{hullratio}
 0\leq1-\frac bs\leq C\rho^{-q/2}
\end{equation}
and
\begin{equation}\label{hullloss}
 0\leq|\Sigma|_g-|\Gamma|_g\leq C|F_\Gamma|_g,
\end{equation}
where $C$ is independent of $\Sigma$.
\end{lem}

\begin{proof}
Let $L$ and $a$ be as in Section~\ref{localarea}. Recall that
$L^{-1}\Sigma$ has Euclidean area $4\pi$ and, by \eqref{coarse},
\[
 \mathcal W_\delta(L^{-1}\Sigma)=16\pi+2a^2,\qquad
 a^2\leq C\rho^{-q}.
\]
Applying the estimates of Bi and Zhou
\cite[Theorem~4.1, (4.1) and (4.17)]{BZ} with small parameter
$a/\sqrt{8\pi}$, we obtain, for some $c\in\R^3$, a parametrization
$X:\Sph\to\widehat\Sigma=L^{-1}\Sigma-c$ satisfying
\begin{equation}\label{hulllip}
 \begin{aligned}
 &\|X-\omega\|_\infty\leq Ca,\\
 &(1-Ca)|p-p'|\leq |X(p)-X(p')|\leq (1+Ca)|p-p'|,
 \qquad p,p'\in\Sph.
 \end{aligned}
\end{equation}
Here the distances are Euclidean. Set $\widehat\Gamma=L^{-1}\Gamma-c$.

By \eqref{hulllip}, $X/|X|$ is homotopic to the identity on $\Sph$.
Thus $\widehat\Sigma$ encloses the origin, as in the proof of
\lemref{euclid}. Since $|X|\geq1-Ca$, both $\widehat\Sigma$ and
$\widehat\Gamma$ enclose $B_{1-Ca}(0)$. The radial projection of
$\widehat\Gamma$ onto $\partial B_{1-Ca}(0)$ is onto and
$1$-Lipschitz. Hence $|\widehat\Gamma|_0\geq4\pi(1-Ca)^2$.
Since $\Gamma\subset\{r\geq\rho\}$, it follows from \eqref{afhyp},
\eqref{coarse} and \eqref{afcontact} that
\[
 (1-C\rho^{-q})(1-Ca)^2\leq\frac{b^2}{L^2}
 \leq\frac{s^2}{L^2}\leq1+C\rho^{-q}.
\]
This proves \eqref{hullratio} since $a\leq C\rho^{-q/2}$.

To prove \eqref{hullloss}, we need to compare the areas of
$\widehat\Sigma$ and $\widehat\Gamma$ off their contact set.
For this purpose we construct a uniformly Lipschitz map of
$\widehat\Gamma$ onto $\widehat\Sigma$ which fixes every point
of $\widehat\Gamma\cap\widehat\Sigma$.

By \eqref{hulllip}, the map $y\mapsto X^{-1}(y)-y$ on
$\widehat\Sigma$ is uniformly Lipschitz and bounded by $Ca$.
Extend each component to $\R^3$ by McShane's extension theorem
\cite{McS} and truncate it to its original range. Denote the
resulting map by $B$. For $y\in\widehat\Gamma$, set
\begin{equation}\label{hullmap}
 P_*(y)=\frac{y+B(y)}{|y+B(y)|}.
\end{equation}
Since $|y|\geq1-Ca$ and $\|B\|_\infty\leq Ca$, we have
$|y+tB(y)|\geq1/2$ for $0\leq t\leq1$. Hence $P_*$ is uniformly
Lipschitz and homotopic to the radial projection, which has degree
one since $\widehat\Gamma$ encloses the origin. Thus $P_*$ maps
$\widehat\Gamma$ onto $\Sph$. On the contact set we have
$y+B(y)=X^{-1}(y)$, so that $X\circ P_*(y)=y$. It follows that
\begin{equation}\label{hullimage}
 \widehat\Sigma\setminus\widehat\Gamma
 \subset (X\circ P_*)(\widehat\Gamma\setminus\widehat\Sigma).
\end{equation}
By the area formula and the Lipschitz bound for $X\circ P_*$,
\[
 |\widehat\Sigma\setminus\widehat\Gamma|_0
 \leq C|\widehat\Gamma\setminus\widehat\Sigma|_0.
\]
Scaling back and comparing $g$ with $\delta$ on $\{r\geq\rho\}$,
we obtain
\[
 |\Sigma|_g-|\Gamma|_g
 =|\Sigma\setminus\Gamma|_g-|F_\Gamma|_g\leq C|F_\Gamma|_g .
\]
\end{proof}

\medskip

\subsection{A trace estimate on the exterior}\label{aftrace}
Let $D$ be a bounded outward-minimizing domain in $(\R^3,h)$
with $C^{1,1}$ boundary $S$ and let $E=\R^3\setminus\overline D$.
We claim that for every nonnegative compactly supported Lipschitz
function $w$ on $\overline E$,
\begin{subequations}
\begin{equation}\label{aftraceone}
 \int_S w\,d\mu_h\leq\int_E|\nabla^h w|\,dV_h.
\end{equation}
Indeed, fix $M>\sup w$ and extend $w$ by the constant $M$ in $D$.
Denote this extension by $W$. Integrating by parts on the two sides
of $S$, we see that the jump of $W$ across $S$ contributes
$(M-w)d\mu_h$ to its total variation. Thus
\begin{equation}\label{jump}
 |DW|_h(\R^3)=\int_E|\nabla^h w|\,dV_h+\int_S(M-w)\,d\mu_h.
\end{equation}
For almost every $t\in(0,M)$, the set $\{W>t\}$ has finite
perimeter and contains $D$. By outward minimality and the coarea
formula,
\[
 M|S|_h\leq\int_0^M P_h(\{W>t\})\,dt=|DW|_h(\R^3),
\]
where $P_h$ denotes the perimeter with respect to $h$.
Substituting \eqref{jump} gives \eqref{aftraceone}.

Suppose now that $h$ is uniformly equivalent to $\delta$ on $E$.
We claim that for every $w\in C_c^\infty(\overline E)$,
\begin{equation}\label{afsob}
 \|w\|_{L^6(E,h)}+\|w\|_{L^4(S,h)}
 \leq C\|\nabla^h w\|_{L^2(E,h)},
\end{equation}
where $C$ depends only on the metric comparison. In fact, the
total variation of the zero extension of $w$ to $D$ is
\[
 \int_E|\nabla^h w|\,dV_h+\int_S|w|\,d\mu_h
 \leq2\int_E|\nabla^h w|\,dV_h
\]
by \eqref{aftraceone} applied to $|w|$. The Euclidean Sobolev
inequality for functions of bounded variation and metric comparison
then give
\begin{equation}\label{tracesobone}
 \|w\|_{L^{3/2}(E,h)}+\|w\|_{L^1(S,h)}
 \leq C\|\nabla^h w\|_{L^1(E,h)}.
\end{equation}
Applying \eqref{tracesobone} to $|w|^4$ and using H\"older's
inequality, we obtain
\[
 \|w\|_{L^6(E,h)}^4+\|w\|_{L^4(S,h)}^4
 \leq C\|w\|_{L^6(E,h)}^3\|\nabla^h w\|_{L^2(E,h)}.
\]
This gives first the $L^6$ estimate on $E$ and then the $L^4$
estimate on $S$. Denote by $\mathcal D(E)$ the completion of
$C_c^\infty(\overline E)$ in the norm $\|\nabla^h\cdot\|_{L^2(E,h)}$.
Then \eqref{afsob} holds for every $w\in\mathcal D(E)$.
Here we impose no boundary condition on $S$.

The smooth approximations of $S$ used in Section~\ref{afdeform}
need not be outward-minimizing. We shall use the following
observation. If, in place of \eqref{aftraceone}, we have
\begin{equation}\label{afrelaxed}
 \lambda\int_S w\,d\mu_h\leq\int_E|\nabla^h w|\,dV_h
\end{equation}
\end{subequations}
for some $\lambda\in[1/2,1]$ and every nonnegative compactly
supported Lipschitz function $w$ on $\overline E$, then
\eqref{afsob} still holds with $C$ independent of $\lambda$.
Indeed, the total variation of the zero extension is now bounded
by $(1+\lambda^{-1})\int_E|\nabla^h w|\,dV_h$, and
$1+\lambda^{-1}\leq3$.

\medskip

\subsection{A mass estimate by harmonic deformation}\label{afdeform}
Since $H_\Gamma=0$ on $F_\Gamma$, the following estimate gives a
lower bound for $m-\mk(\Gamma)$ in terms of $|F_\Gamma|_g$ when
$\mk(\Gamma)$ is close to $m$.

\begin{thm}\label{afgain}
Suppose that \eqref{afhyp} holds and $0<m=\adm<\infty$.
Let $S$ be the connected
$C^{1,1}$ boundary of a bounded outward-minimizing domain
enclosing the core. Write $b=s_g(S)$.
If $\rho(S)$ is sufficiently large and $\mk(S)\ge3m/4$, then
\begin{equation}\label{afgainineq}
 m-\mk(S)\ge\frac{c}{b}
       \big|\{x\in S:H_g(x)\le c_0/b\}\big|_g
\end{equation}
for some $c,c_0>0$ independent of $S$.
\end{thm}

\begin{proof}
We use a harmonic conformal change of the metric. The behavior
of the ADM mass and the least area enclosing the boundary under
such changes was studied by Jauregui \cite[Sections~4 and~5]{Jau}.

We first consider a smooth connected boundary $S$ enclosing the
core, with $\rho(S)$ sufficiently large and $\mk(S)>0$. We assume
that \eqref{afrelaxed} holds with $h=g$ and $\lambda\in[1/2,1]$.
In Step~6 we shall approximate the boundary in the theorem
by smooth surfaces for which $\lambda\to1$.

Let $E$ be the exterior of $S$, $\nu$ the unit normal pointing
into $E$ and $b=s_g(S)$. Since $S$ encloses $B_{\rho(S)}(0)$,
radial projection onto $\partial B_{\rho(S)}(0)$ and \eqref{afhyp}
give
\begin{equation}\label{bradius}
 4\pi b^2=|S|_g\geq(1-C\rho(S)^{-q})\,4\pi\rho(S)^2 .
\end{equation}
This estimate holds also for $C^{1,1}$ boundaries. Since
$E\subset\{r\geq\rho(S)\}$, the constant in \eqref{afsob} is
independent of $S$ and $\lambda$.

\noindent{\bf Step~1. The exterior Neumann problem.}
We set $\widehat g=u^4g$, where $u=1-v$ and $v$ is harmonic on
$E$. As we shall see in Step~3, the ADM mass decreases by
$\frac1{2\pi}\int_S\partial_\nu u\,d\mu_g$. To control the change
in the Willmore functional, we choose $\partial_\nu u$ to be small
and supported where $|H_g|$ is small.

Fix $d>0$ to be chosen below. Let $f$ be a smooth function on $S$
satisfying
\begin{equation}\label{afdata}
 0\le f\le d/b,\qquad
 \operatorname{supp}f\subset\{|H_g|\le2d/b\},\qquad
 Q=\int_S f\,d\mu_g\le\pi m .
\end{equation}
Consider the exterior Neumann problem
\begin{equation}\label{afneum}
 \Delta_{g}v=0\quad\text{in }E,\qquad
 -\partial_{\nu}v=f\quad\text{on }S,\qquad v\to0
 \quad\text{at infinity}.
\end{equation}
By H\"older's inequality and \eqref{afsob},
\[
 \left|\int_S f\varphi\,d\mu_g\right|
 \leq C\|f\|_{L^{4/3}(S,g)}\|\nabla^g\varphi\|_{L^2(E,g)},
 \qquad \varphi\in\mathcal D(E).
\]
By the Riesz representation theorem, there exists a unique
$v\in\mathcal D(E)$ such that for every $\varphi\in\mathcal D(E)$,
\begin{equation}\label{afweak}
 \int_E\langle\nabla^{g}v,\nabla^{g}\varphi\rangle_{g}\,dV_{g}
         =\int_S f\varphi\,d\mu_{g}.
\end{equation}
By elliptic regularity, $v$ is smooth up to $S$. Since the outward
unit normal of $E$ along $S$ is $-\nu$, integration by parts in
\eqref{afweak} gives $\Delta_g v=0$ in $E$ and $-\partial_\nu v=f$
on $S$.

It remains to verify the condition at infinity. For $T$ large, set
$A_T=\{T<r<2T\}$ and $A'_T=\{T/2<r<4T\}\subset E$. By \eqref{afhyp},
the metrics $(g_{ij}(Ty))$ are uniformly elliptic and bounded in
$C^{1,\alpha}$ on $\{1/2<|y|<4\}$ for $0<\alpha<1$. Applying the
interior estimates to $v(Ty)$ and using $v\in L^6(E,g)$, we obtain
\begin{equation}\label{annulardecay}
 \sup_{A_T}\big(|v|+T|\partial v|+T^2|\partial^2v|\big)
 \leq CT^{-1/2}\|v\|_{L^6(A'_T,g)}=o(T^{-1/2}).
\end{equation}
In particular, $v\to0$. Recall that $1/2<q<1$. Thus
\[
 \Delta_g r^{-q}=q(q-1)r^{-2-q}+O(r^{-2-2q})<0
\]
for $r$ sufficiently large. Choose $C$ so that $|v|\leq Cr^{-q}$
on a fixed large coordinate sphere. Since $v\to0$, the maximum
principle applied to $\pm v-Cr^{-q}$ gives the same bound outside
the sphere. Using $\|v\|_{L^6(A'_T,g)}\leq CT^{1/2-q}$ in
\eqref{annulardecay}, we obtain
\begin{equation}\label{neumanndecay}
 v=O_2(r^{-q}).
\end{equation}
The constant in \eqref{neumanndecay} may depend on $S$ and $f$.

\noindent{\bf Step~2. A uniform bound on the conformal factor.}
For $k>0$, both $(-v-k)_+$ and $(v-k)_+$ are compactly supported
Lipschitz functions on $\overline E$ since $v\to0$ at infinity.
Thus they belong to $\mathcal D(E)$ by approximation. Taking
$\varphi=(-v-k)_+$ in \eqref{afweak}, we obtain
\[
 -\int_E|\nabla^g(-v-k)_+|^2\,dV_g
 =\int_S f(-v-k)_+\,d\mu_g\geq0.
\]
By \eqref{afsob}, $(-v-k)_+=0$. Letting $k\downarrow0$ gives $v\geq0$.

For $k\geq0$, set $v_k=(v-k)_+$ and $A(k)=|\{x\in S:v(x)>k\}|_g$.
Since $v_0=v$, we may take $\varphi=v_k$ in \eqref{afweak} also
for $k=0$. By \eqref{afsob} and H\"older's inequality,
\[
 \|v_k\|_{L^4(S)}^2
 \leq C\int_E|\nabla^g v_k|^2\,dV_g
 =C\int_S fv_k\,d\mu_g
 \leq C\|f\|_\infty A(k)^{3/4}\|v_k\|_{L^4(S)}.
\]
For $\ell>k$, we have $(\ell-k)A(\ell)^{1/4}\leq\|v_k\|_{L^4(S)}$.
Hence
\begin{equation}\label{leveliteration}
 A(\ell)\leq\left(\frac{C\|f\|_\infty}{\ell-k}\right)^4 A(k)^3 .
\end{equation}
If $f=0$, then $v=0$. Otherwise, following Stampacchia
\cite[Lemma~4.1(i)]{Stamp}, set $K=4C\|f\|_\infty |S|_g^{1/2}$
and $k_i=K(1-2^{-i})$. We claim that $A(k_i)\leq2^{-2i}|S|_g$.
This is clear for $i=0$. If it holds for $i$, then
\eqref{leveliteration} and $k_{i+1}-k_i=2^{-i-1}K$ give
\[
 A(k_{i+1})\leq 2^{4i-4}|S|_g^{-2}A(k_i)^3
 \leq 2^{-2i-4}|S|_g\leq 2^{-2(i+1)}|S|_g.
\]
Thus $A(K)=0$ and $v\leq K$ on $S$ by continuity.
By the maximum principle, \eqref{afdata} and $|S|_g^{1/2}=2\sqrt\pi\,b$,
\[
 0\leq v\leq K\leq C'd\quad\text{on }\overline E.
\]
Choosing $d$ sufficiently small, independently of $S$, $f$ and
$\lambda$, we obtain
\begin{equation}\label{ubounds}
 \tfrac12\leq u\leq1.
\end{equation}

\noindent{\bf Step~3. The mass and Willmore energy.}
Extend the metric $\widehat g=u^4g$ on $\overline E$
smoothly to the bounded side of $S$. By \eqref{neumanndecay},
$\widehat g=\delta+O_2(r^{-q})$. Since $\Delta_g u=0$ by
\eqref{afneum}, on $\overline E$ we have
\begin{equation}\label{conformalscalar}
 R_{\widehat g}=u^{-5}(-8\Delta_g u+R_g u)=u^{-4}R_g\geq0 .
\end{equation}

Let $\nu_T$ be the outward $g$-unit normal of the coordinate
sphere $C_T$.
Integrating $\Delta_g u=0$ between $S$ and $C_T$ and using
$\partial_\nu u=f$, we have
\begin{equation}\label{harmonicflux}
 Q=\int_{C_T}\partial_{\nu_T}u\,d\mu_g
  =\int_{C_T}\partial_r u\,d\mu_{0,x}+O(T^{1-2q}).
\end{equation}
Indeed, $\nu_T-\partial_r=O(T^{-q})$,
$d\mu_g=(1+O(T^{-q}))\,d\mu_{0,x}$ and $|\partial u|=O(T^{-1-q})$.
By \eqref{admfield} and \eqref{neumanndecay}, we have
\begin{equation}\label{conformalflux}
 \begin{aligned}
 J_x(\widehat g-\delta)_i-J_x(g-\delta)_i
 &=(u^4-1)J_x(g-\delta)_i
       +4u^3(g_{ij}\partial_j u-g_{jj}\partial_i u)\\
 &=-8\partial_i u+O(r^{-1-2q}).
 \end{aligned}
\end{equation}
Integrating the Euclidean normal component over $C_T$ and using
\eqref{harmonicflux}, we obtain
\[
 \int_{C_T}\langle J_x(\widehat g-\delta)-J_x(g-\delta),
              \partial_r\rangle_\delta\,d\mu_{0,x}
 =-8Q+O(T^{1-2q}).
\]
Since $2q>1$, letting $T\to\infty$ gives the mass formula of
Jauregui \cite[(6)]{Jau}. Using also \eqref{afdata}, we obtain
\begin{equation}\label{masschange}
 \adm(\widehat g)=m-\frac{Q}{2\pi}\geq \frac m2 .
\end{equation}

On the other hand, since $\partial_\nu u=f$ on $S$, we have
$H_{\widehat g}=u^{-2}(H_g+4f/u)$ and $d\mu_{\widehat g}=u^4d\mu_g$.
Since $|H_g|\leq2d/b$ on the support of $f$ and
$0\leq f/u\leq2f\leq2d/b$ by \eqref{afdata} and \eqref{ubounds},
\[
 (H_g+4f/u)^2-H_g^2
 =8H_g f/u+16f^2/u^2\leq96(d/b)f.
\]
Integrating over $S$, we obtain
\begin{equation}\label{willmorechange}
 \mathcal W_{\widehat g}(S)=\int_S(H_g+4f/u)^2\,d\mu_g
       \leq\mathcal W_g(S)+96\frac d b Q .
\end{equation}

\noindent{\bf Step~4. The change in capacity.}
Set $b_{\rm cap}=\sqrt{C_1^{\widehat g}(S)/(4\pi)}$. Taking
$\psi=(1-\operatorname{dist}_{\widehat g}(\cdot,S)/\epsilon)_+$
in \eqref{capacity} with $p=1$ and $h=\widehat g$, we obtain
\begin{equation}\label{capupper}
 4\pi b_{\rm cap}^2\leq |S|_{\widehat g}\leq |S|_g=4\pi b^2.
\end{equation}
Indeed, the energy of $\psi$ is the $\widehat g$-volume of the
outer $\epsilon$-collar divided by $\epsilon$, which tends to
$|S|_{\widehat g}$ as $\epsilon\downarrow0$. The second inequality
follows from $u\leq1$.

To estimate $b_{\rm cap}$ from below, we shall apply
\eqref{afrelaxed} to a test function involving $u^4$. We first
estimate the integral of $|\nabla u|=|\nabla v|$ over $\{v>\tau\}$
for $0<\tau<1/2$. We omit the subscript $g$ in this step.

For $t>0$, take $\varphi_t=\min\{v,t\}=v-(v-t)_+$ in
\eqref{afweak}. By Step~2, $\varphi_t\in\mathcal D(E)$ and
\begin{equation}\label{truncenergy}
 \int_{\{v<t\}}|\nabla v|^2\,dV
 =\int_E|\nabla\varphi_t|^2\,dV
 =\int_S f\varphi_t\,d\mu\leq tQ.
\end{equation}
Since $\varphi_t=t$ on $\{v>t\}$, it follows from \eqref{afsob}
and \eqref{truncenergy} that
\begin{equation}\label{truncvolume}
 t^6\operatorname{Vol}(\{v>t\})\leq\|\varphi_t\|_6^6\leq C(tQ)^3.
\end{equation}
Using \eqref{truncenergy} with $2t$ in place of $t$ and
\eqref{truncvolume}, we obtain by the Cauchy--Schwarz inequality
\begin{equation}\label{truncshell}
 \int_{\{t<v\leq2t\}}|\nabla v|\,dV
 \leq (2tQ)^{1/2}\operatorname{Vol}(\{v>t\})^{1/2}
 \leq C Q^2/t.
\end{equation}
Here $\{v=2t,\ \nabla v\ne0\}$ has zero volume by the implicit
function theorem. Summing \eqref{truncshell}
over $t=2^k\tau$, $k\geq0$, gives
\begin{equation}\label{trunctail}
 \int_{\{v>\tau\}}|\nabla v|\,dV
 \leq C\sum_{k=0}^\infty\frac{Q^2}{2^k\tau}\leq C'\frac{Q^2}{\tau}.
\end{equation}

Let $\psi$ be admissible for $C_1^{\widehat g}(S)$. Since
$\widehat g=u^4g$, we have
\begin{equation}\label{conformalenergy}
 |\nabla^{\widehat g}\psi|_{\widehat g}\,dV_{\widehat g}
 =u^4|\nabla\psi|\,dV.
\end{equation}
The function $1-(1-\psi)u^4$ equals one on $S$, but it need not
vanish near infinity. To use \eqref{afrelaxed}, we therefore set
\begin{equation}\label{trunctest}
 L_\tau=(1-\tau)^4,\qquad B_\tau=\min\{u^4,L_\tau\},\qquad
 w=L_\tau-(1-\psi)B_\tau.
\end{equation}
Then $w\geq0$ and $w=L_\tau$ on $S$. Since $v\to0$ at infinity,
we have $B_\tau=L_\tau$ and $\psi=0$ outside a compact set.
Thus $w$ has compact support. By \eqref{ubounds}, $\psi$ is
Lipschitz with respect to $g$. Since $u$ is smooth and $B_\tau$
is constant near infinity, $B_\tau$ and hence $w$ are Lipschitz
as well. Almost everywhere on $E$ we have
\[
 \nabla w=B_\tau\nabla\psi-(1-\psi)\nabla B_\tau,\qquad
 \nabla B_\tau=-4u^3\mathbf 1_{\{v>\tau\}}\nabla v.
\]
Applying \eqref{afrelaxed} to $w$ and using $B_\tau\leq u^4$
and $0\leq\psi\leq1$, we obtain
\begin{equation}\label{truncestimate}
 \begin{aligned}
 \lambda L_\tau\,4\pi b^2
 &\leq\int_E|\nabla w|\,dV\\
 &\leq\int_E u^4|\nabla\psi|\,dV
       +4\int_{\{v>\tau\}}|\nabla v|\,dV\\
 &\leq\int_E|\nabla^{\widehat g}\psi|_{\widehat g}\,dV_{\widehat g}
       +C Q^2/\tau,
 \end{aligned}
\end{equation}
where we used \eqref{trunctail} and \eqref{conformalenergy} in
the last inequality. Taking the infimum over $\psi$ and using
$1-L_\tau\leq4\tau$, we have
\[
 b_{\rm cap}^2\geq\lambda b^2-C\left(\tau b^2+\frac{Q^2}{\tau}\right).
\]
If $Q>0$, we take $\tau=Q/b$, which is less than $1/2$ by
\eqref{bradius} and \eqref{afdata} for $\rho(S)$ large. If $Q=0$,
we let $\tau\downarrow0$. In either case,
$b_{\rm cap}^2\geq\lambda b^2-K_1bQ$. Since $b_{\rm cap}\leq b$
by \eqref{capupper}, we conclude that
\begin{equation}\label{capchange}
 b_{\rm cap}\geq b_{\rm cap}^2/b\geq\lambda b-K_1Q.
\end{equation}

\noindent{\bf Step~5. Comparison of the masses.}
By \eqref{neumanndecay}, \eqref{conformalscalar} and
\eqref{masschange}, we may apply \lemref{aflate} with $h=\widehat g$.
Using \eqref{willmorechange} and $b_{\rm cap}\leq b$, we obtain
\begin{equation}\label{smoothcomparison}
 \begin{aligned}
 m-\frac{Q}{2\pi}
 &\geq\frac{b_{\rm cap}}{32\pi}\big(16\pi-\mathcal W_{\widehat g}(S)\big)\\
 &\geq\frac{b_{\rm cap}}b\mk(S)-K_2dQ,
 \end{aligned}
\end{equation}
where $K_2=96/(32\pi)$. Since $\mk(S)>0$, it follows from
\eqref{capchange} that
\begin{equation}\label{afqbound}
 m-\frac{Q}{2\pi}\geq\left(\lambda-K_1\frac Qb\right)\mk(S)-K_2dQ.
\end{equation}
The constants $K_1$ and $K_2$ are independent of $S$, $f$ and
$\lambda\in[1/2,1]$.

\noindent{\bf Step~6. Approximation of the $C^{1,1}$ boundary.}
We now return to the boundary $S$ in the theorem. Choose $d$
as in Step~2 so that $K_2d\leq1/(24\pi)$. By \eqref{bradius},
we may also assume that $K_1m/b\leq1/(24\pi)$.

\smallskip
\noindent\emph{Approximation by smooth graphs.}
Let $\nu$ be the outward unit normal of $S$. Approximating $\nu$
in $C^0$, choose a smooth vector field $Y$ near $S$ such that
$\langle Y,\nu\rangle_g>0$ on $S$. The flow of $Y$ starting on $S$ gives a
$C^{1,1}$ collar of $S$. The time function on this collar vanishes
on $S$ and has derivative one along $Y$. On a smaller closed
collar, approximate it in $C^1$ by a smooth function whose
derivative along $Y$ is positive and whose values on the two
boundary components have opposite signs. Its zero set $P$ is
smooth and meets each flow line in the collar exactly once.

Taking $P$ sufficiently close to $S$, we may use the flow of $Y$
to identify a neighborhood of $S$ with $P\times(-t_0,t_0)$.
In these smooth coordinates, $S=\{t=\xi(y)\}$ for some
$\xi\in C^{1,1}(P)$ with $|\xi|<t_0/2$. By mollification in local
charts and a partition of unity, choose smooth functions $\xi_i$
converging to $\xi$ in $C^1(P)$ and $W^{2,2}(P)$. Set
$S_i=\{t=\xi_i(y)\}$. Choose $\chi\in C_c^\infty((-t_0,t_0))$
equal to one on $[-t_0/2,t_0/2]$ and define
\begin{equation}\label{smoothmap}
 \Phi_i(y,t)=\big(y,t+\chi(t)(\xi_i(y)-\xi(y))\big).
\end{equation}
Extend $\Phi_i$ by the identity outside the collar. Since
$1+\chi'(t)(\xi_i-\xi)>0$ for large $i$, $\Phi_i$ is a $C^1$
diffeomorphism mapping $S$ onto $S_i$, and $\Phi_i\to\Id$ in $C^1$.
Taking the collar disjoint from $B_{\rho(S)/2}(0)$, we see that
$S_i$ encloses the core and $\rho(S_i)\geq\rho(S)/2$.

Let $E$ be the exterior of $S$, $E_i=\Phi_i(E)$ and $b_i=s_g(S_i)$.
Denote by $J_i^S$ the surface Jacobian of $\Phi_i|_S$ with respect
to $g$. The mean
curvature of a graph is affine in the second derivatives of its
height, with coefficients depending smoothly on the point, the
height and its first derivatives. Since $\xi_i\to\xi$ in $C^1$
and $W^{2,2}$, we obtain
\begin{equation}\label{smoothcurvature}
 H_{S_i}\circ\Phi_i\longrightarrow H_S\quad\text{in }L^2(S,d\mu_g).
\end{equation}
Here the normals point into the respective exteriors. Since
$J_i^S\to1$ uniformly, \eqref{smoothcurvature} gives
$\mathcal W_g(S_i)\to\mathcal W_g(S)$. Thus
\begin{equation}\label{smoothmass}
 b_i\to b,\qquad \mk(S_i)\to\mk(S)>0.
\end{equation}

\smallskip
\noindent\emph{The trace inequality on $S_i$.}
Since $\Phi_i\to\Id$ in $C^1$ and $\Phi_i=\Id$ off a fixed compact
set, we may choose $\epsilon_i\downarrow0$ such that
\[
 J_i^S\leq1+\epsilon_i,\qquad
 J_i\geq1-\epsilon_i,\qquad |d\Phi_i|_{\rm op}\leq1+\epsilon_i,
\]
where $J_i$ and $|d\Phi_i|_{\rm op}$ are the volume Jacobian and
operator norm with respect to $g$. Let $w$ be a nonnegative
compactly supported Lipschitz function on $\overline E_i$.
Applying \eqref{aftraceone} to $w\circ\Phi_i$ and changing
variables, we have
\[
 \begin{aligned}
 \frac{1}{1+\epsilon_i}\int_{S_i}w\,d\mu_g
 &\leq\int_S w\circ\Phi_i\,d\mu_g
 \leq\int_E|\nabla^g(w\circ\Phi_i)|\,dV_g\\
 &\leq\frac{1+\epsilon_i}{1-\epsilon_i}
               \int_{E_i}|\nabla^g w|\,dV_g.
 \end{aligned}
\]
Hence \eqref{afrelaxed} holds on $S_i$ with
\begin{equation}\label{lambdalimit}
 \lambda_i=\frac{1-\epsilon_i}{(1+\epsilon_i)^2}\longrightarrow1.
\end{equation}

\smallskip
\begin{samepage}
\noindent\emph{Choice of the Neumann data and passage to the limit.}
Choose $\eta\in C_c^\infty(\R)$ such that $0\leq\eta\leq1$,
$\eta=1$ on $[-1,1]$ and $\eta=0$ outside $(-2,2)$. On $S_i$ set
\[
 f_i=\theta_i\frac d{b_i}\eta\left(\frac{b_iH_{S_i}}d\right),
 \qquad Q_i=\int_{S_i}f_i\,d\mu_g,
\]
where $\theta_i$ is the largest number in $[0,1]$ for which
$Q_i\leq\pi m$.
\end{samepage}
Then $f_i$ satisfies \eqref{afdata} and
\begin{equation}\label{smoothdata}
 Q_i=\min\left\{\pi m,\frac d{b_i}
           \int_{S_i}\eta\left(\frac{b_iH_{S_i}}d\right)d\mu_g\right\}.
\end{equation}
By \eqref{smoothcurvature} and $b_i\to b$, we have
$b_i(H_{S_i}\circ\Phi_i)\to bH_S$ in $L^2(S)$. Since $\eta$ is
Lipschitz and $J_i^S\to1$ uniformly, pulling the integral in
\eqref{smoothdata} back to $S$ gives
\begin{equation}\label{qlimit}
 Q_i\longrightarrow Q_*=\min\left\{\pi m,\frac db
          \int_S\eta\left(\frac{bH_S}d\right)d\mu_g\right\}.
\end{equation}

For $i$ large, $\mk(S_i)>0$ and $\lambda_i\geq1/2$. We may
therefore apply \eqref{afqbound} to $S_i$ with $f=f_i$.
Since the capacity no longer appears in this inequality, we may
pass to the limit using only \eqref{smoothmass}, \eqref{lambdalimit}
and \eqref{qlimit}. Thus
\[
 m-\frac{Q_*}{2\pi}\geq\left(1-K_1\frac{Q_*}b\right)\mk(S)-K_2dQ_*.
\]
Rearranging gives
\begin{equation}\label{deficit}
 \left(1-K_1\frac{Q_*}b\right)(m-\mk(S))
 \geq\left(\frac1{2\pi}-K_2d-K_1\frac mb\right)Q_*.
\end{equation}
By the choice of $d$ and $\rho(S)$, we have
$K_2d+K_1m/b\leq1/(12\pi)$ and $0\leq K_1Q_*/b\leq1/24$.
Hence $5Q_*/(12\pi)\leq m-\mk(S)\leq m/4$ by the hypothesis
on $\mk(S)$. Thus $Q_*<\pi m$ and \eqref{qlimit} gives
\begin{equation}\label{afcontinuous}
 m-\mk(S)\geq\frac{5d}{12\pi b}
              \int_S\eta\left(\frac{bH_S}d\right)d\mu_g.
\end{equation}
Finally, $H_S\geq0$ almost everywhere by \eqref{outwardmean}.
Thus $\eta(bH_S/d)=1$ almost everywhere on $\{H_S\leq d/b\}$.
This proves \eqref{afgainineq} with $c_0=d$ and $c=5d/(12\pi)$.
\end{proof}

\medskip

\section{Proof of \thmref{pen}}\label{rig}
In this section, we shall provide the proof of  \thmref{pen}.
\begin{proof}
Let $\Sigma$ be a smooth embedded two-sphere in the end with
$\rho=\rho(\Sigma)$ sufficiently large. We may assume that
$\mk(\Sigma)\geq m$. Since $m>0$, we have
$\mathcal W_g(\Sigma)<16\pi$ and, by \eqref{afsmall}, $\Sigma$
encloses the core.

\newcommand{\rigstep}[2]{%
  \par
  \noindent\pdfbookmark[2]{Step #1. #2}{rig.step.#1}%
  {\bf Step~#1. #2.}}
\rigstep{1}{The minimizing hull}
Let $\Gamma$ be the boundary of the strictly outward-minimizing
hull of the domain enclosed by $\Sigma$. As in Section~\ref{afhull},
write $s=s_g(\Sigma)$, $b=s_g(\Gamma)$ and
$F_\Gamma=\Gamma\setminus\Sigma$. We claim that $\Gamma=\Sigma$.

By \eqref{hullwillmore} and \eqref{hullratio}, for $\rho$
sufficiently large,
\[
 \mk(\Gamma)\geq\frac bs\mk(\Sigma)\geq\frac bs m\geq\frac{3m}4.
\]
Since $\Gamma$ encloses $B_\rho(0)$, we have $\rho(\Gamma)\geq\rho$
and $b\geq c_1\rho$ by \eqref{bradius}. Applying \thmref{afgain}
to $\Gamma$ and using \eqref{hullloss}, we obtain
\begin{equation}\label{hullgain}
 \begin{aligned}
 \frac cb\big|\{H_\Gamma\leq c_0/b\}\big|_g
 &\leq m-\mk(\Gamma)\leq m\left(1-\frac bs\right)\\
 &=\frac{m(|\Sigma|_g-|\Gamma|_g)}{4\pi s(s+b)}
 \leq\frac{Cm}{b^2}|F_\Gamma|_g.
 \end{aligned}
\end{equation}
On the other hand, $H_\Gamma=0$ on $F_\Gamma$ by \eqref{afcontact}.
Thus the left-hand side of \eqref{hullgain} is at least
$c|F_\Gamma|_g/b$. Taking $\rho$ so large that $cb>Cm$, we have
$|F_\Gamma|_g=0$. By \eqref{hullloss}, $|\Sigma\setminus\Gamma|_g=0$
as well. Since the two sets are relatively open in the respective
surfaces, $\Gamma=\Sigma$, as claimed.

It now follows from \eqref{hullgain} that $\mk(\Sigma)=m$ and
$\{H_\Sigma\leq c_0/s\}$ has area zero. By continuity,
$H_\Sigma\geq c_0/s>0$ on $\Sigma$.

This proves \eqref{exterior} for $\rho(\Sigma)\geq b_{\rm P}$
with $b_{\rm P}>r_{\rm end}$ sufficiently large. We also take
$b_{\rm P}$ so large that on $\{r\geq b_{\rm P}\}$ we have
$R_g\geq0$ and the metric extended in Section~\ref{deformation}
agrees with the original one.

\rigstep{2}{Local rigidity}
Suppose now that $\rho(\Sigma)\geq b_{\rm P}$ and $\mk(\Sigma)=m$.
Denote by $N$ the closed exterior of $\Sigma$. Since $\Sigma$
encloses the core, $N\subset\{r\geq b_{\rm P}\}$. Thus every
smooth embedded two-sphere $S\subset N$ satisfies
$\rho(S)\geq b_{\rm P}$. By Step~1,
\begin{equation}\label{exteriormass}
 \mk(S)\leq m,\qquad \mk(S)=m\ \Longrightarrow\ H_S>0,
\end{equation}
where $H_S$ is taken with respect to the outward unit normal.

Let $S$ be either $\Sigma$ or a smooth embedded two-sphere in
$N^\circ$ with $\mk(S)=m$. Since $H_S>0$, the inverse mean
curvature flow
\[
 \partial_t X=\frac{\nu}{H},\qquad X(p,0)=p,\quad p\in S,
\]
has a smooth solution for a short time (see the proof of
\cite[Lemma~2.4]{HI}). Here $\nu$ and $H$ denote the outward
unit normal and the mean curvature of $S_t=X(S,t)$, respectively.
Since $S$ is compact and the initial velocity is transverse to
$S$, we may take $T>0$ so small that $X$ embeds $S\times[0,T]$
into $N$ and $S_t\subset N^\circ$ for $0<t\leq T$.

Set $s(t)=s_g(S_t)$ and let $h_t$ and $A_t$ be the induced metric
and second fundamental form of $S_t$. We use the same notation
for their pullbacks to $S$.
By Geroch's monotonicity formula \cite{Geroch} (see also
\cite[pp.~395--396]{HI}), we have
\begin{equation}\label{geroch}
 \frac{d}{dt}\mk(S_t)=\frac{s(t)}{32\pi}
 \int_{S_t}\left(R_g+|A_t-\tfrac12 Hh_t|^2+2|\nabla_{S_t}\log H|^2\right)\,d\mu_g
 \geq0.
\end{equation}
On the other hand, $\mk(S_t)\leq m=\mk(S)$ by \eqref{exteriormass}.
Hence $\mk(S_t)=m$ for $0\leq t\leq T$. Since $R_g\geq0$, it
follows from \eqref{geroch} that on each $S_t$,
\begin{equation}\label{rigidflow}
 R_g=0,\qquad A_t=\tfrac12 Hh_t,\qquad \nabla_{S_t}H=0.
\end{equation}

Following \cite[Section~8]{HI}, we use the first variation of
the metric and \eqref{rigidflow} to obtain
\[
 \partial_t h_t=\frac{2A_t}H=h_t.
\]
Hence $h_t=e^th_0$ and $s(t)=s(0)e^{t/2}$. Since $H$ is constant
on each $S_t$, we have
\[
 m=\mk(S_t)=\frac{s(t)}2\left(1-\frac{s(t)^2H(t)^2}4\right).
\]
In particular, $s(0)>2m$. Moreover, $X^*g=H(t)^{-2}dt^2+h_t$,
so the arclength
\[
 \ell(t)=\int_0^t\frac{dv}{H(v)}
\]
is the same along all the flow lines. Setting
$\gamma_S=s(0)^{-2}h_0$ and using $\ell$ as the parameter,
we obtain
\begin{equation}\label{collar}
 X^*g=d\ell^2+s(\ell)^2\gamma_S,\qquad
 s'=\frac{sH}2=\sqrt{1-\frac{2m}s},\qquad s''=\frac m{s^2}.
\end{equation}
In particular, the curves $\ell\mapsto X(p,\ell)$ are unit-speed
geodesics normal to $S$.

Let $K_{\gamma_S}$ be the Gauss curvature of $\gamma_S$. By the
Ricci curvature formula for a warped product,
\begin{equation}\label{collarric}
 X^*\Ric_g=-\frac{2s''}s\,d\ell^2+
 \big(K_{\gamma_S}-(s')^2-ss''\big)\gamma_S.
\end{equation}
Taking the trace and using \eqref{rigidflow} and \eqref{collar}
gives
\[
 0=R_g=-\frac{4s''}s+\frac{2}{s^2}\big(K_{\gamma_S}-(s')^2\big)
      =\frac{2}{s^2}(K_{\gamma_S}-1).
\]
Thus $(S,\gamma_S)$ is isometric to the standard unit sphere and
the metric in \eqref{collar} is Schwarzschild.

\rigstep{3}{Extension to the exterior}
We now take $S=\Sigma$ in \eqref{collar}. Then $s(0)=a=s_g(\Sigma)$
and $\gamma_\Sigma=a^{-2}g|_{T\Sigma}$. Since $a>2m$, the solution
of $s'=\sqrt{1-2m/s}$ satisfies
\[
 0<\sqrt{1-2m/a}\leq s'(\ell)<1.
\]
Hence it is defined for all $\ell\geq0$ and $s(\ell)\to\infty$
as $\ell\to\infty$.

With respect to the complete metric on $\R^3$ in
Section~\ref{deformation}, let
\[
 F(p,\ell)=\exp_p(\ell\nu(p)),\qquad p\in\Sigma,\quad \ell\geq0,
\]
where $\nu$ is the outward unit normal of $\Sigma$. By Step~2,
for $T>0$ sufficiently small,
\begin{equation}\label{normalcollar}
 F(\Sigma\times(0,T))\subset N^\circ,\qquad
 F^*g=d\ell^2+s(\ell)^2\gamma_\Sigma\quad\text{on }\Sigma\times[0,T).
\end{equation}
Let $L$ be the supremum of all $T>0$ for which \eqref{normalcollar}
holds. For a related argument in the case of a product metric,
see Nunes
\cite[proof of Theorem~5]{Nunes}.

We claim that the normal geodesics do not intersect, even at
$\ell=L$ if $L<\infty$. Indeed, on $\Sigma\times(0,L)$ the map
$F$ is a local isometry by \eqref{normalcollar}. Since
$K_{\gamma_\Sigma}=1$, it follows from \eqref{collarric} that
the eigenvalues of $\Ric_g$ are $-2m/s^3$, $m/s^3$ and $m/s^3$.
Setting $J=|\Ric_g|_g^2$, we have
\begin{equation}\label{invariant}
 J\circ F=j(\ell):=\frac{6m^2}{s(\ell)^6},\qquad
 (\nabla^g J)\circ F=j'(\ell)\partial_\ell F.
\end{equation}
The second identity follows from the first since $\partial_\ell F$
is a unit normal to the slices. By smoothness, the metric identity
in \eqref{normalcollar} and both identities in \eqref{invariant}
hold also at $\ell=0$ and at $\ell=L$ if $L<\infty$.

Suppose that $F(p,\ell)=F(p',\ell')$. Since
$j'=-36m^2s'/s^7<0$, the first identity in \eqref{invariant} gives
$\ell=\ell'$ and the second gives
$\partial_\ell F(p,\ell)=\partial_\ell F(p',\ell)$. By uniqueness
for the geodesic equation, the two geodesics agree back to
$\ell=0$. Thus $p=p'$.

Suppose now that $L<\infty$. By the metric identity in
\eqref{normalcollar}, $F_L=F(\cdot,L)$ is an immersion. It is
therefore an embedding by injectivity and compactness. Moreover,
$S_L=F_L(\Sigma)$ lies in $N$ and is disjoint from
$F(\Sigma,0)=\partial N$. Hence $S_L\subset N^\circ$.

Let $\eta(F_L(p))=\partial_\ell F(p,L)$. Differentiating the
induced metric in \eqref{normalcollar} and letting $\ell\uparrow L$,
we obtain
\[
 F_L^*g=s(L)^2\gamma_\Sigma,\qquad
 F_L^*A_\eta=s(L)s'(L)\gamma_\Sigma.
\]
Thus $H_\eta=2s'(L)/s(L)>0$ and
\[
 \mk(S_L)=\frac{s(L)}2\big(1-s'(L)^2\big)=m.
\]
Since $S_L\subset N^\circ$, \eqref{exteriormass} gives
$H_{S_L}>0$ with respect to the outward unit normal. As
$H_\eta>0$, this normal is $\eta$.

We may therefore apply Step~2 to $S_L$. By uniqueness for the
geodesic equation, the outward normal geodesic from $F_L(p)$ is
$u\mapsto F(p,L+u)$. Moreover,
\[
 F_L^*\gamma_{S_L}=s(L)^{-2}F_L^*g=\gamma_\Sigma.
\]
The area radius of the new slices satisfies the equation in
\eqref{collar} with initial value $s(L)$ and hence equals $s(L+u)$.
It follows that for some $\epsilon>0$,
\[
 F^*g=d\ell^2+s(\ell)^2\gamma_\Sigma
 \quad\text{on }\Sigma\times[L,L+\epsilon].
\]
Since $S_L$ is compact and contained in $N^\circ$, we may take
$\epsilon$ so small that these slices lie in $N^\circ$. This
contradicts the definition of $L$. Thus $L=\infty$.

Finally, let $y\in N^\circ$. Since $(\R^3,g)$ is complete and
$\Sigma$ is compact, there exists a unit-speed minimizing geodesic
$c:[0,d]\to\R^3$ from $\Sigma$ to $y$. By minimality, $c$ cannot
meet $\Sigma$ again, so $c((0,d])\subset N^\circ$. By the first
variation of length, $\dot c(0)$ is normal to $\Sigma$. Hence
$\dot c(0)=\nu(c(0))$ and $y=F(c(0),d)$.

Thus $F$ is a bijective local isometry and, by Step~2, a
diffeomorphism up to the boundary. Identifying $(\Sigma,\gamma_\Sigma)$
with $(\Sph,\sigma)$ and setting $\tau=s(\ell)$ in
\eqref{normalcollar}, we obtain
\begin{equation}\label{schwarzschild}
 g=\frac{d\tau^2}{1-2m/\tau}+\tau^2\sigma,\qquad a\leq\tau<\infty.
\end{equation}
Conversely, the sphere $\{\tau=a\}$ in \eqref{schwarzschild} has
area $4\pi a^2$ and mean curvature $2\sqrt{1-2m/a}/a$. Hence
its Hawking mass is $m$.
\end{proof}

\medskip

\noindent\textbf{Acknowledgements.}
I began working on this problem in 2018 as a postdoctoral fellow
under the supervision of Professor Yuguang Shi. The overall strategy
of the proof grew out of his suggestions and our discussions during
that time.

In my first draft, Theorem~\ref{pen} was restricted to asymptotically
Schwarzschild manifolds. After reading the draft, Professor Shi
suggested that I explore whether the result could be extended to
general asymptotically flat manifolds. This suggestion led to the
main result of the present paper. I subsequently decided to divide
the original manuscript into the present paper and its companion entitled 
\emph{"Global Maximizers of the Hawking Mass in Asymptotically
Schwarzschild Manifolds"}. I am deeply grateful to Professor Shi
for his guidance and encouragement.

I would also like to thank Professor Yuxiang Li, whose advice on
area-constrained Willmore minimizers I have sought many times over
the past several years.

\medskip 

\noindent\textbf{Use of generative AI.}  ChatGPT 6.1, 6.2 and 6.3 was instrumental in helping me work out many technical details of the proofs, particularly concerning the key quantitive estimate of the total mean curvature and projected Willmore equation (our next paper). It also helped me draft and polish the manuscript. The author takes
full responsibility for the contents of this paper.
\end{document}